\documentclass[11pt]{article}
\usepackage[margin=25mm]{geometry} 
\usepackage[T1]{fontenc}
\usepackage{lmodern}
\usepackage{amsmath,amssymb,amsthm,mathtools}
\usepackage{microtype}
\usepackage[normalem]{ulem} 
\usepackage{tikz}
\usetikzlibrary{arrows.meta}
\usepackage[colorlinks=true,citecolor=blue,linkcolor=blue,urlcolor=blue]{hyperref}

\numberwithin{equation}{section}

\newtheorem{theorem}{Theorem}[section]
\newtheorem{proposition}[theorem]{Proposition}
\newtheorem{lemma}[theorem]{Lemma}
\newtheorem{corollary}[theorem]{Corollary}
\newtheorem{conjecture}[theorem]{Conjecture}
\theoremstyle{definition}

\theoremstyle{remark}
\newtheorem{remark}[theorem]{Remark}

\newcommand{\R}{\mathbb R}
\newcommand{\C}{\mathbb C}
\newcommand{\E}{\mathbb E}
\newcommand{\Pp}{\mathbb P}
\newcommand{\capa}{\operatorname{cap}}
\newcommand{\dd}{\,\mathrm d}
\newcommand{\gE}{\gamma_{\mathrm E}}
\newcommand{\CbE}{\mathrm C\beta\mathrm E}

\begin{document}
\title{Gap probabilities for the circular $\boldsymbol\beta$-ensemble}
\author{%
  Taiyang Xu\thanks{Email: \nolinkurl{taiyang.xu@uclouvain.be} and \nolinkurl{tyxu19@outlook.com}}
\\[0.3em]
  \emph{Research Institute in Mathematics and Physics, UCLouvain}, \\ \emph{1348 Louvain-La-Neuve, Belgium}.
}
\date{\today}
\maketitle

\begin{abstract}
In this paper, we establish uniform large-$n$ asymptotics for gap probabilities in the circular $\beta$-ensemble up to and including the constant term.
The result holds for every fixed $\beta>0$ and covers both the macroscopic and mesoscopic regimes.
As applications, we derive the large gap asymptotics for the Sine$_\beta$ process, including the multiplicative constant, and obtain a quantitative upper tail bound for the $k$-th largest gap in the circular ensemble.
\end{abstract}

\begin{quote}
\end{quote}

\tableofcontents

\section{Introduction and main results}
The circular $\beta$-ensemble (C$\beta$E) represents a fundamental family of statistical models in random matrix theory (RMT), generalizing the classical circular ensembles introduced in the seminal work of Dyson \cite{Dyson1962I,Dyson1962II}.
When $\beta=1$, $2$ and $4$, the C$\beta$E corresponds to the circular orthogonal ensemble (COE), circular unitary ensemble (CUE), and circular symplectic ensemble (CSE), respectively.
Killip and Nenciu \cite{KillipNenciu2004} gave a random matrix realization of the C$\beta$E for every $\beta>0$.

For $\beta>0$, the circular $\beta$-ensemble of size $n$ is the probability measure on $[0,2\pi)^n$ with density
\begin{equation}
 \frac{1}{\mathcal Z_{n,\beta}}
 \prod_{1\le j<k\le n}|e^{\mathrm i\theta_j}-e^{\mathrm i\theta_k}|^\beta,
 \qquad
 \mathcal Z_{n,\beta}
 =(2\pi)^n\frac{\Gamma(1+n\beta/2)}{\Gamma(1+\beta/2)^n}.
 \label{eq:CbetaE-density}
\end{equation}
A central object of interest in the spectral statistics of the C$\beta$E is the gap probability, which represents the probability that a specific arc contains no eigenvalues.
For $0<\alpha<\pi$, let
\begin{equation}
 P_{n,\beta}(\alpha)
 :=\Pp_{\CbE_n}\bigl(\theta_j \notin (2\pi-\alpha,2\pi)\cup [0,\alpha)
 \text{ for }j=1,\ldots,n\bigr).
 \label{eq:gap-probability}
\end{equation}
Then we have the exact identity for the gap probability 
\begin{equation}
P_{n,\beta}(\alpha)
 =\frac{1}{\mathcal Z_{n,\beta}}
 \int_{\alpha}^{2\pi-\alpha}\cdots\int_{\alpha}^{2\pi-\alpha}
 \prod_{1\le j<k\le n}|e^{\mathrm i\theta_j}-e^{\mathrm i\theta_k}|^\beta
 \prod_{j=1}^n \dd \theta_j.
 \label{eq:gap-probability-integral}
\end{equation}

For $\beta=2$ (CUE), the eigenangles form a determinantal point process.
The gap probability can be expressed as the Fredholm determinant of the sine kernel in the thermodynamic limit ($n \to \infty$) \cite{Dyson1962II}.
Jimbo, Miwa, M\^ori and Sato \cite{JMMS1980} characterized the limiting determinant through the $\sigma$-form of Painlev\'e V; see also \cite[Section~III.A]{TracyWidom1994}.
Alternatively, this gap probability can also be written as a Toeplitz determinant with a discontinuous symbol \cite{Widom1971}, and Widom's strong Szeg\H{o} limit theorem for circular arcs gives fixed-arc large $n$ asymptotics, including the constant term.
Riemann--Hilbert analysis provides a further approach to these asymptotics \cite{Krasovsky2004,DIKZ2007}.
For $\beta=1,4$, the eigenangles instead form Pfaffian point processes.
Regarding the other classical symmetry classes, precise asymptotics of the generating function can be obtained from the relations between orthogonal, unitary and symplectic ensembles \cite{CGMY}.

However, these classical determinantal and Pfaffian formulas do not extend directly to arbitrary $\beta>0$.
For fixed gaps, the one-cut expansion of Borot and Guionnet \cite{BorotGuionnet} and the Jordan-arc partition function formula of Courteaut, Johansson and Viklund \cite{CJV} provide two approaches to partition function asymptotics for arbitrary $\beta>0$.
See also \cite{ValkoViragCircular2020,ForresterShen2026} for further results on the circular $\beta$-ensemble.

Our first main result is the following uniform asymptotics as $n\to\infty$.
\begin{theorem}\label{thm:main}
Fix $\beta>0$. There exists $M_\beta>0$ such that, uniformly for integers $n\geq1$ and angles $\alpha\in(0,\pi)$ satisfying $n\sin(\alpha/2)\geq M_\beta$,
\begin{multline}
 P_{n,\beta}(\alpha)
 =\exp\bigg( \frac{\beta}{2}n^2\log\cos\frac{\alpha}{2}
 +\frac{\beta-2}{2}n\log\frac{1+\sin(\alpha/2)}{\cos(\alpha/2)}\\
 +\gamma_\beta\log\bigl(2n\sin(\alpha/2)\bigr)+\log\tau_\beta
 +O_\beta\!\left(\frac{1}{n\sin(\alpha/2)}\right)\bigg),
 \label{eq:closed-mesoscopic}
\end{multline}
where
\begin{equation}
\gamma_\beta=\frac14\left(\frac{\beta}{2}+\frac{2}{\beta}-3\right), \qquad 
 \tau_\beta
 =(2\pi)^{3/2}
 2^{\,3-\frac43(\frac{\beta}{2}+\frac{2}{\beta})}
 \rho_2(1,\tfrac{2}{\beta})^{-3},
 \label{eq:tau-rho}
\end{equation}
$\rho_2$ is the Stirling modular form defined by
\begin{align}
 \rho_2(1,t)
 :={}&(2\pi)^{3/4}
 t^{-1/4+(t+t^{-1})/12}e^{p(t)}
 \prod_{m=1}^\infty\frac{e^{q(mt)}}{\Gamma(1+mt)},\label{eq:rho-definition}\\
 p(t):={}&-\frac{\gE}{12t}-\frac{t}{12}+t\zeta'(-1),\label{eq:p-stirling}\\
 q(x):={}&\left(x+\frac12\right)\log x-x+\frac12\log(2\pi)+\frac1{12x},\label{eq:q-stirling}
\end{align}
and $\gamma_{\mathrm{E}}\approx 0.5772$ denotes Euler's constant.
\end{theorem}

For reference, the constants at the classical values are
\begin{equation}
 \begin{aligned}
 \tau_1&=2^{5/12}e^{\frac32\zeta'(-1)},
 &\qquad
 \tau_2&=2^{1/3}e^{3\zeta'(-1)},
 &\qquad
 \tau_4&=2^{-29/24}e^{\frac32\zeta'(-1)}.
 \end{aligned}
 \label{eq:classical-tau}
\end{equation}

In the macroscopic regime, where $\alpha\in(0,\pi)$ is fixed, the remainder in the exponent of \eqref{eq:closed-mesoscopic} is $O_{\alpha,\beta}(n^{-1})$.
In the mesoscopic regime, where $\alpha\to0$ and $n\alpha\to\infty$, it is $O_\beta((n\alpha)^{-1})$ since $\sin(\alpha/2)\sim\alpha/2$.
For $\beta=2$, Krasovsky \cite{Krasovsky2004} combined Widom's fixed-arc asymptotics with a uniform estimate for $\partial_\alpha\log P_{n,2}(\alpha)$ to derive the large gap asymptotics in the bulk limit.
Deift, Its, Krasovsky and Zhou \cite{DIKZ2007} later proved that the expansion of $\log P_{n,2}(\alpha)$ has a uniform remainder of
order $(n\sin(\alpha/2))^{-1}$. Theorem~\ref{thm:main} extends this uniform error bound to every fixed $\beta>0$.

We also consider the Sine$_\beta$ point process on $\R$, which arises as the bulk limit of the circular $\beta$-ensemble under the scaling $\theta\mapsto n\theta$ \cite[Theorem~6]{ValkoViragCircular2020}.
In this normalization, the process has intensity $1/(2\pi)$.
Thus the expected number of points in an interval of length $\lambda$ is $\lambda/(2\pi)$.
For $\lambda>0$, define its gap probability by
\begin{equation}
 p_\beta(\lambda)
 :=\Pp\!\left(\#\bigl(\mathrm{Sine}_\beta\cap
       (-\lambda/2,\lambda/2)\bigr)=0\right),
 \label{eq:sine-gap-probability}
\end{equation}
where $\#$ denotes the number of points.
For $\beta=2$, where $p_2(\lambda)$ is expressed as the Fredholm determinant of the sine kernel, the large gap asymptotics were obtained via Riemann--Hilbert analysis by Deift, Its and Zhou \cite{DeiftItsZhou1997}, with the explicit constant determined by Krasovsky \cite{Krasovsky2004}, Ehrhardt \cite{Ehrhardt2006}, and Deift, Its, Krasovsky and Zhou \cite{DIKZ2007}.
Ehrhardt \cite{Ehrhardt2007} also evaluated the corresponding constants for the orthogonal and symplectic bulk gap probabilities.

For general $\beta>0$, Valk\'o and Vir\'ag described the Sine$_\beta$ process through the Brownian carousel \cite{ValkoViragBrownian2009}.
Holcomb and Valk\'o \cite[Theorem~1]{HolcombValko2015} established a large deviation principle for its normalized counting function, describing deviations of the average particle density from its mean over large intervals.
Our next theorem gives the large gap asymptotics of $p_\beta(\lambda)$, including an explicit constant term, for every fixed $\beta>0$.

\begin{theorem}[Large gap asymptotics for the Sine$_\beta$ process]\label{thm: sine_beta}
For every fixed $\beta>0$, as $\lambda\to\infty$,
\begin{equation}
 p_\beta(\lambda)
 =\exp\left(-\frac{\beta\lambda^2}{64}
       +\left(\frac\beta8-\frac14\right)\lambda
       +\gamma_\beta\log\lambda+\log\kappa_\beta
       +O(\lambda^{-1})\right),
 \label{eq:sine-uniform-large-gap}
\end{equation}
where $\gamma_\beta$ is given in \eqref{eq:tau-rho} and
\begin{equation}
 \kappa_\beta
 =2^{-\gamma_\beta}\tau_\beta
 =(2\pi)^{3/2}
 2^{\frac{45-19(\beta/2+2/\beta)}{12}}
 \rho_2(1,\tfrac2\beta)^{-3}.
 \label{eq:kappa-rho}
\end{equation}
\end{theorem}

\begin{remark}
Valk\'o and Vir\'ag \cite[Theorem~1]{ValkoVirag} proved \eqref{eq:sine-uniform-large-gap} with an $o(1)$ remainder in the exponent and a positive constant $\kappa_\beta$ that was not evaluated explicitly for general $\beta>0$.
Theorem~\ref{thm: sine_beta} evaluates this constant explicitly and strengthens the logarithmic remainder to $O(\lambda^{-1})$.
The value of $\kappa_\beta$ in \eqref{eq:kappa-rho} agrees with Forrester's prediction
\cite[Conjecture~13, equation~(3--8)]{Forrester2014} after rescaling the intensity from $1/\pi$ to $1/(2\pi)$.
For $\beta=1,2,4$, the formula recovers the known constants \cite[Section~1]{ValkoVirag}:
\begin{equation}
 \kappa_1=2^{13/24}e^{\frac32\zeta'(-1)},
 \qquad
 \kappa_2=2^{7/12}e^{3\zeta'(-1)},
 \qquad
 \kappa_4=2^{-13/12}e^{\frac32\zeta'(-1)}.
 \label{eq:classical-kappa}
\end{equation}
\end{remark}

We finally turn to the largest gaps between consecutive eigenangles.
Ben Arous and Bourgade \cite[Theorems~1.3 and~1.7]{BenArousBourgade2013} proved that the largest gaps in the CUE and in the bulk of the Gaussian unitary ensemble (GUE) are of order $\sqrt{\log n}/n$, as predicted heuristically by Vinson \cite{Vinson2001}.
For each fixed $k$, Feng and Wei \cite{FengWei} subsequently determined the limiting law of the rescaled $k$-th largest gap in both settings. 
More recently, Charlier \cite[Theorem~1.2]{CharlierLargest} extended the GUE result to a class of unitary-invariant Hermitian matrix ensembles with non-Gaussian potentials.
For related results on generalized Wigner matrices, see~\cite{LandonLopattoMarcinek2020,Bourgade2022}.

Feng and Wei \cite[Section~1]{FengWei} conjectured that the largest
C$\beta$E gap $m_1^{(n)}$ satisfies
$$
 \frac{nm_1^{(n)}}{8\sqrt{(\log n)/\beta}}\longrightarrow1
 \quad\text{in }L^p,
 \qquad \beta>0,\quad p>0.
$$
For every fixed $\beta>0$ and integer $k\geq1$, the uniform asymptotics in Theorem~\ref{thm:main} yield the following quantitative upper tail bound for the $k$-th largest gap after explicit centering and scaling.

\begin{corollary}\label{cor:largest-gap-upper}
Fix $\beta>0$ and an integer $k\geq1$. 
Let the eigenangles $0\leq\theta_1<\cdots<\theta_n<2\pi$ be sampled according to \eqref{eq:CbetaE-density}, and let $m_k^{(n)}$ denote the $k$-th largest gap of the form $\theta_{j+1}-\theta_j$.
Also put $\theta_{n+1}=\theta_1+2\pi$ so that the gap across the origin is included.
Using $\gamma_\beta$ and $\kappa_\beta$ from \eqref{eq:tau-rho} and \eqref{eq:kappa-rho}, define
\begin{equation}
 \delta_\beta
 =\frac{(\beta-2)^2}{4\beta}
  +\log\left[\frac{\pi\sqrt\beta}{2}\,\kappa_\beta
              \left(\frac8{\sqrt\beta}\right)^{\gamma_\beta}\right].
 \label{eq:largest-gap-shift}
\end{equation}
For $n\geq2$, define the rescaled gaps $\tau_k^{(n)}$ via
\begin{equation}
 m_k^{(n)}
 =\frac8n\sqrt{\frac{\log n}{\beta}}
  +\frac{4(\beta-2)}{\beta n}
  +\frac4{n\sqrt{\beta\log n}}
    \left(\frac{\gamma_\beta+1}{2}\log\log n
          +\delta_\beta+\tau_k^{(n)}\right).
 \label{eq:largest-gap-rescaling}
\end{equation}
As $n\to\infty$, for every $x\in\R$,
\begin{equation}
 \Pp\bigl(\tau_k^{(n)}>x\bigr)
 \leq\min\left\{1,\frac{e^{-x}}k\right\}
       +O\bigl((\log n)^{-1/2}\bigr),
 \label{eq:largest-gap-upper}
\end{equation}
where the remainder is uniform for $x$ in any fixed compact subset of
$\R$.  In particular,
\begin{equation}
 \limsup_{n\to\infty}\Pp\bigl(\tau_k^{(n)}>x\bigr)
 \leq\min\left\{1,\frac{e^{-x}}k\right\}.
 \label{eq:largest-gap-upper-limit}
\end{equation}
\end{corollary}

For every fixed $\beta>0$, integer $k\geq1$, and $\varepsilon>0$,
\begin{equation}
 \Pp\left(m_k^{(n)}>\left(\frac8{\sqrt\beta}+\varepsilon\right)
                         \frac{\sqrt{\log n}}n\right)\longrightarrow0.
 \label{eq:largest-leading-upper}
\end{equation}
This follows from \eqref{eq:largest-gap-rescaling} and \eqref{eq:largest-gap-upper-limit} by letting $x\to\infty$ after $n\to\infty$.
For $k=1$, this confirms the upper bound in probability predicted by Feng and Wei's conjecture \cite[Section~1]{FengWei}.

To obtain the conjectured limiting law of $\tau_k^{(n)}$, it suffices to
show that for each fixed $x\in\R$ the number of rescaled gaps exceeding
$x$ converges in distribution to $\operatorname{Poisson}(e^{-x})$.
Subsection~\ref{sec:largest-gap-discussion} discusses the
missing estimates for the higher factorial moments of this count.

\paragraph{Proof strategy.}
In Section~\ref{sec:factorization}, we use the Cayley transformation to
write the gap probability as the product of an explicit factor and a relative
partition function on a fixed interval. We also derive the asymptotics of
the Selberg--Dyson normalization constant.

The key step in Section~\ref{sec:mesoscopic} is to use a Ward identity
to express the logarithmic derivative of the relative partition function
in terms of two moments. In Section~\ref{sec:moment-estimates}, we use
the same identity to derive equations for these moments and to bound
the fluctuation terms uniformly as the gap shrinks.
We then integrate the resulting estimate for the logarithmic derivative
and use the normalization from Section~\ref{sec:factorization} to prove
Theorem~\ref{thm:main} in both the macroscopic and mesoscopic regimes.

In Section~\ref{sec:sine-large-gaps}, we derive a uniform finite-$n$
estimate for the gap probability under the bulk scaling. Passing to the
limit gives the large gap asymptotics for the Sine$_\beta$ process
in Theorem~\ref{thm: sine_beta}.
Section~\ref{sec:largest-gaps} combines the finite-$n$ estimate
with the derivative estimate from Section~\ref{sec:moment-estimates} to
evaluate the expected number of gaps above a given threshold.
Markov's inequality then gives the upper tail bound for the $k$-th
largest gap in Corollary~\ref{cor:largest-gap-upper}.

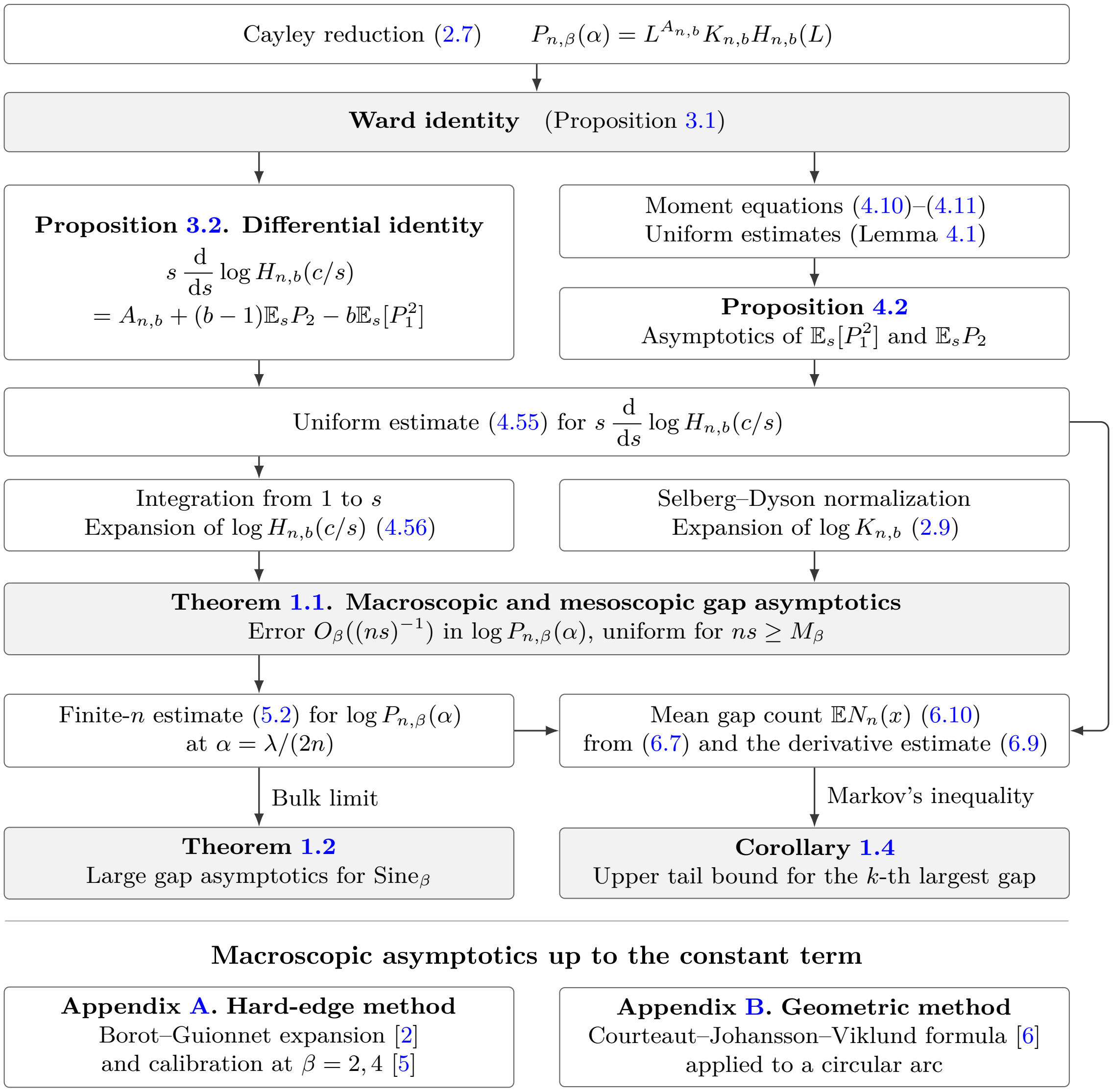
\begin{figure}[!t]
\centering
\begin{tikzpicture}[
  >={Latex[length=1.8mm,width=1.35mm]},
  flow/.style={->,semithick,draw=black!78},
  box/.style={draw=black!60,rounded corners=2pt,align=center,
    text width=6.6cm,minimum height=.80cm,inner sep=4pt,font=\footnotesize},
  wide/.style={box,text width=14.1cm},
  result/.style={fill=black!5},
  note/.style={inner sep=1.5pt,fill=white,font=\footnotesize}
]
 \node[wide] (cayley) at (0,0)
   {Cayley reduction \eqref{eq:exact-hard-factorization}\qquad
    \mbox{$P_{n,\beta}(\alpha)=L^{A_{n,b}}K_{n,b}H_{n,b}(L)$}};
 \node[wide,result] (ward) at (0,-1.19)
   {\textbf{Ward identity}\quad (Proposition~\ref{prop:um-ward-identity})};
 \draw[flow] (cayley) -- (ward);

 \node[box,minimum height=2.36cm] (diff) at (-3.75,-3.22)
   {\textbf{Proposition~\ref{prop:meso-differential-identity}. Differential identity}\\[3pt]
    \mbox{$s\,\dfrac{\dd}{\dd s}\log H_{n,b}(c/s)$}\\[2pt]
    \mbox{$=A_{n,b}+(b-1)\E_s P_2-b\E_s[P_1^2]$}};
 \node[box] (eqs) at (3.75,-2.53)
   {Moment equations \eqref{eq:meso-ward-P1}--\eqref{eq:ward-eta-mean}\\
    Uniform estimates (Lemma~\ref{lem:um-fourth-moments})};
 \node[box] (mom) at (3.75,-3.91)
   {\textbf{Proposition~\ref{prop:meso-refined-moments}}\\
    Asymptotics of $\E_s[P_1^2]$ and $\E_s P_2$};
 \draw[flow] (ward.south -| diff.north) -- (diff.north);
 \draw[flow] (ward.south -| eqs.north) -- (eqs.north);
 \draw[flow] (eqs) -- (mom);

 \node[wide] (slope) at (0,-5.24)
   {Uniform estimate \eqref{eq:meso-H-leading-derivative} for \mbox{$s\,\dfrac{\dd}{\dd s}\log H_{n,b}(c/s)$}};
 \draw[flow] (diff.south) -- (diff.south |- slope.north);
 \draw[flow] (mom.south) -- (mom.south |- slope.north);

 \node[box] (h) at (-3.75,-6.50)
   {Integration from $1$ to $s$\\
    Expansion of $\log H_{n,b}(c/s)$ \eqref{eq:meso-uniform-H}};
 \node[box] (k) at (3.75,-6.50)
   {Selberg--Dyson normalization\\
    Expansion of $\log K_{n,b}$ \eqref{eq:K-asymptotic}};
 \draw[flow] (slope.south -| h.north) -- (h.north);
 \node[wide,result] (theorem) at (0,-7.90)
   {\textbf{Theorem~\ref{thm:main}. Macroscopic and mesoscopic gap asymptotics}\\
    Error $O_\beta((ns)^{-1})$ in $\log P_{n,\beta}(\alpha)$, uniform for \mbox{$ns\geq M_\beta$}};
 \draw[flow] (h.south) -- (h.south |- theorem.north);
 \draw[flow] (k.south) -- (k.south |- theorem.north);

 \node[box] (finite) at (-3.75,-9.41)
   {Finite-$n$ estimate \eqref{eq:sine-finite-n-bound} for $\log P_{n,\beta}(\alpha)$\\
    at \mbox{$\alpha=\lambda/(2n)$}};
 \node[box] (count) at (3.75,-9.41)
   {Mean gap count $\E N_n(x)$ \eqref{eq:largest-count-mean}\\
    from \eqref{eq:largest-hole-threshold} and the derivative estimate \eqref{eq:largest-scaled-derivative}};
 \draw[flow] (theorem.south -| finite.north) -- (finite.north);
 \draw[flow] (finite) -- (count);
 \draw[flow,rounded corners=3pt] (slope.east) -- (7.72,-5.24) |- (count.east);
 \node[box,result] (sine) at (-3.75,-11.20)
   {\textbf{Theorem~\ref{thm: sine_beta}}\\
    Large gap asymptotics for Sine$_\beta$};
 \node[box,result] (largest) at (3.75,-11.20)
   {\textbf{Corollary~\ref{cor:largest-gap-upper}}\\
    Upper tail bound for the $k$-th largest gap};
 \draw[flow] (finite) -- (sine) node[midway,note,right=3pt] {Bulk limit};
 \draw[flow] (count) -- (largest) node[midway,note,right=3pt] {Markov's inequality};

 \draw[black!35] (-7.18,-11.98) -- (7.18,-11.98);
 \node[font=\small\bfseries] at (0,-12.47)
   {Macroscopic asymptotics up to the constant term};
 \node[box,minimum height=1.12cm] at (-3.75,-13.55)
   {\textbf{Appendix~\ref{app:hard-edge}. Hard-edge method}\\
    Borot--Guionnet expansion~\cite{BorotGuionnet}\\
    and calibration at \mbox{$\beta=2,4$}~\cite{CGMY}};
 \node[box,minimum height=1.12cm] at (3.75,-13.55)
   {\textbf{Appendix~\ref{sec:geometric derivation}. Geometric method}\\
    Courteaut--Johansson--Viklund formula~\cite{CJV}\\
    applied to a circular arc};
\end{tikzpicture}
\caption{Proof of Theorem~\ref{thm:main} and its applications. All three approaches use \eqref{eq:K-asymptotic}. For fixed $\alpha$, both appendices recover $\log P_{n,\beta}(\alpha)$ up to $o(1)$.}
\label{fig:proof-strategy}
\end{figure}

For fixed gaps, we give two further derivations of the expansion through its constant term.
Appendix~\ref{app:hard-edge} combines the Borot--Guionnet expansion \cite{BorotGuionnet}
with the classical circular ensemble formulas \cite{CGMY}.
Appendix~\ref{sec:geometric derivation} applies the Jordan-arc formula of
Courteaut, Johansson and Viklund \cite{CJV} to the allowed circular arc.
Figure~\ref{fig:proof-strategy} summarizes the proofs.

\paragraph{Notations.}
Throughout the paper we use the notations
\begin{equation}
 b=\frac{\beta}{2},
 \qquad
 s=\sin\frac{\alpha}{2},
 \qquad
 c=\cos\frac{\alpha}{2}, \qquad L=\cot\frac{\alpha}{2}=\frac cs.
 \label{eq:notation}
\end{equation}
We also set
\begin{equation}
 A_{n,b}:=bn(n-1)+n=bn^2+(1-b)n.
 \label{eq:A-nb}
\end{equation}

\section{Exact factorization and normalization}\label{sec:factorization}
\subsection{Cayley reduction}\label{sec: hard edge and relative asymptotics}\label{sec:hard-hard-reduction}
The change of variables
\begin{equation}
x=\frac{\cot(\theta/2)}{L}  \label{eq:Cayley-main}
\end{equation}
maps the arc $[\alpha,2\pi-\alpha]$ onto $[-1,1]$, with $\theta=\alpha$ corresponding to $x=1$ and $\theta=2\pi-\alpha$ to $x=-1$.  
Let $x_j=\cot(\theta_j/2)/L$.  
Since
\begin{equation}
 |\dd\theta|=\frac{2L\,\dd x}{1+L^2x^2},
 \qquad
 |e^{\mathrm i\theta_j}-e^{\mathrm i\theta_k}|
 =\frac{2L|x_j-x_k|}
 {\sqrt{(1+L^2x_j^2)(1+L^2x_k^2)}},
 \label{eq:Cayley-identities}
\end{equation}
we obtain
\begin{equation}
 P_{n,\beta}(\alpha)
 =\frac{(2L)^{A_{n,b}}}{\mathcal Z_{n,\beta}}
 I_{n,b}(L),
 \label{eq:gap-hard-hard-exact}
\end{equation}
where $A_{n,b}$ is defined in \eqref{eq:A-nb} and
\begin{equation}
 I_{n,b}(L)
 :=\int_{[-1,1]^n}|\Delta(x)|^{2b}
 \prod_{j=1}^n(1+L^2x_j^2)^{-bn+b-1}\prod_{j=1}^n\dd x_j,
 \label{eq:I-nb}
\end{equation}
with $\Delta(x)=\prod_{1\leq j<k\leq n}(x_k-x_j)$ the Vandermonde determinant.  
Applying the Selberg integral \cite[Eq.~(1.1) with $(\alpha,\beta,\gamma)=(1,1,b)$ and the change of variables $x_j=2u_j-1$]{ForresterWarnaar}, gives
\begin{equation}
 I_{n,b}(0)
 =2^{A_{n,b}}
 \prod_{j=0}^{n-1}
 \frac{\Gamma(1+bj)^2\Gamma(1+b(j+1))}
 {\Gamma(2+b(n+j-1))\Gamma(1+b)}.
 \label{eq:I-zero-Selberg}
\end{equation}
Now write
\begin{equation}\label{eq: Inb(L) and Hnb(L)}
 I_{n,b}(L)=I_{n,b}(0)H_{n,b}(L),
 \qquad
 H_{n,b}(L)=\frac{I_{n,b}(L)}{I_{n,b}(0)}.
\end{equation}
Substitution into \eqref{eq:gap-hard-hard-exact} yields
\begin{equation}
 P_{n,\beta}(\alpha)
 =L^{A_{n,b}}K_{n,b}H_{n,b}(L),
 \label{eq:exact-hard-factorization}
\end{equation}
where using \eqref{eq:CbetaE-density} and \eqref{eq:I-zero-Selberg},
\begin{align}
 K_{n,b}
 &:=
 \frac{2^{A_{n,b}}I_{n,b}(0)}{\mathcal Z_{n,\beta}} =
 2^{2A_{n,b}}(2\pi)^{-n}
 \frac{\displaystyle\prod_{j=1}^{n-1}\Gamma(1+bj)^3}
 {\displaystyle\prod_{j=n-1}^{2n-2}\Gamma(2+bj)}.
 \label{eq:K-exact}
\end{align}
Now our task is to evaluate the asymptotics of $K_{n,b}$ and $H_{n,b}(L)$.

\subsection{Asymptotics of the normalization constant}\label{sec:normalization}
In this section, we establish the following lemma by using the asymptotics of Gamma function.

\begin{lemma}\label{lem:gamma-product}
For fixed $b>0$,
\begin{equation}
 \log K_{n,b}
 =(b-1)n\log2+\gamma_\beta\log(2n)+\log\tau_\beta+O(n^{-1}),
 \label{eq:K-asymptotic}
\end{equation}
where $\tau_\beta$ is given by \eqref{eq:tau-rho}.
\end{lemma}

\begin{proof}
Let
\begin{equation}
 \mathcal A_b(N)=\sum_{j=1}^N\log\Gamma(1+bj),
 \qquad \mathcal A_b(0)=0.
 \label{eq:Ab-definition}
\end{equation}
For $n\geq2$, using $\Gamma(2+bj)=(1+bj)\Gamma(1+bj)$, the logarithm of \eqref{eq:K-exact} could be written exactly as
\begin{multline}
 \log K_{n,b}
 =2A_{n,b}\log2-n\log(2\pi)
 +3\mathcal A_b(n-1)-\mathcal A_b(2n-2)+\mathcal A_b(n-2)
 \\-n\log b-\log\Gamma(2n-1+b^{-1})
 +\log\Gamma(n-1+b^{-1}),
 \label{eq:R-in-Ab}
\end{multline}
where the last two gamma factors come from  $1+bj=b(j+b^{-1})$ and the identity
$$
 \prod_{j=n-1}^{2n-2}(j+b^{-1})
 =\frac{\Gamma(2n-1+b^{-1})}{\Gamma(n-1+b^{-1})}.
$$

Set
$$
 \varepsilon_{\rm St}(x)=\log\Gamma(1+x)-q(x),
$$
where $q$ is defined in \eqref{eq:q-stirling}.
Using Stirling's formula, we get $\varepsilon_{\rm St}(x)=O(x^{-3})$, and hence, for fixed $b>0$,
\begin{equation}\label{eq: decomposition of mathcal A_b(N)}
 \mathcal A_b(N)=\sum_{j=1}^Nq(bj)+\sum_{j=1}^N\varepsilon_{\rm St}(bj).
\end{equation}
The second sum converges to a constant with $O(N^{-2})$ tail, and the first summand is given by
$$
 q(bj)=bj\log j+b(\log b)j+\frac12\log j
 +\frac12\log b-bj+\frac12\log(2\pi)+\frac1{12bj}.
$$
Applying the Euler--Maclaurin formula to $q(bj)$, it follows that
\begin{align*}
 &\sum_{j=1}^N j\log j=\left(\frac{N^2}{2}+\frac N2+\frac1{12}\right)\log N-\frac{N^2}{4}+\frac1{12}-\zeta'(-1)+O(N^{-2}),\\
 &\sum_{j=1}^N\log j=\left(N+\frac12\right)\log N-N+\frac12\log(2\pi)+\frac1{12N}+O(N^{-3}),\\
 &\sum_{j=1}^N j=\frac{N^2+N}{2},\\
 &\sum_{j=1}^N\frac1j=\log N+\gE+\frac1{2N}+O(N^{-2}).
\end{align*}
Substitution into \eqref{eq: decomposition of mathcal A_b(N)} yields
\begin{multline}
 \mathcal A_b(N)
 =\left[
 \frac b2N^2+\frac{b+1}{2}N
 +\frac b{12}+\frac14+\frac1{12b}
 \right]\log N
 +\left(\frac b2\log b-\frac{3b}{4}\right)N^2
 \\
 +\left(
 \frac{b+1}{2}\log b+\frac12\log(2\pi)-\frac{b+1}{2}
 \right)N
 +k_b+O_b(N^{-1}).
 \label{eq:Ab-asymptotic}
\end{multline}
Collecting the terms independent of $N$ gives
$$
 k_b=b\left(\frac1{12}-\zeta'(-1)\right)
 +\frac14\log(2\pi)+\frac{\gE}{12b}
 +\sum_{j=1}^{\infty}\bigl(\log\Gamma(1+bj)-q(bj)\bigr).
$$
Taking logarithms in the product \eqref{eq:rho-definition} at $t=b$ and evaluating $p(b)$ via \eqref{eq:p-stirling}, we obtain
$$
 k_b=\log(2\pi)+\left(-\frac14+\frac{b+b^{-1}}{12}\right)\log b
       -\log\rho_2(1,b).
$$
Using the inversion identity
$$
 \log\frac{\rho_2(1,b^{-1})}{\rho_2(1,b)}
 =\left(\frac34-\frac{b+b^{-1}}{12}\right)\log b,
$$
we derive
\begin{equation}
 k_b=\frac12\log b+\log(2\pi)-\log\rho_2(1,b^{-1}).
 \label{eq:Kb-rho}
\end{equation}
This agrees with \cite[Proposition~7, Eq.~(2--19)]{Forrester2014} with $\tau=b^{-1}$ there.

Using Stirling's formula again, we have
\begin{align}
 \log\Gamma(2n-1+b^{-1})
 &=\left(2n+b^{-1}-\tfrac32\right)\log(2n)-2n
   +\tfrac12\log(2\pi)+O_b(n^{-1}),\label{eq:K-gamma-2n}\\
 \log\Gamma(n-1+b^{-1})
 &=\left(n+b^{-1}-\tfrac32\right)\log n-n
   +\tfrac12\log(2\pi)+O_b(n^{-1}).\label{eq:K-gamma-n}
\end{align}
Substituting the expansion \eqref{eq:Ab-asymptotic} at $N=n-1,\,2n-2,\,n-2$, and \eqref{eq:K-gamma-2n}--\eqref{eq:K-gamma-n} into \eqref{eq:R-in-Ab}, we obtain
$$
 \log K_{n,b}
 =(b-1)n\log 2+\gamma_\beta\log n+\log\mathsf C_b+O_b(n^{-1}),
$$
where, by \eqref{eq:Kb-rho},
\begin{align}
 \log \mathsf C_b
 ={}&3k_b-\frac32\log(2\pi b)
 +\frac{27-13(b+b^{-1})}{12}\log2
 \nonumber\\
 ={}&\frac32\log(2\pi)-3\log\rho_2(1,b^{-1})
 +\frac{27-13(b+b^{-1})}{12}\log2.
 \label{eq:Cb-constant}
\end{align}
By writing $\log n=\log (2n)-\log 2$, we get $\tau_\beta=2^{-\gamma_\beta}\mathsf C_b$, which agrees with \cite[Conjecture~13, Eq.~(3--8)]{Forrester2014}.

This proves \eqref{eq:K-asymptotic}.
\end{proof}

\section{From the Ward identity to a differential identity}\label{sec:mesoscopic}

By the exact factorization \eqref{eq:exact-hard-factorization},
$$
 P_{n,\beta}(\alpha)=L^{A_{n,b}}K_{n,b}H_{n,b}(L),\qquad
 H_{n,b}(L)=\frac{I_{n,b}(L)}{I_{n,b}(0)}.
$$
Lemma~\ref{lem:gamma-product} gives the asymptotics of $K_{n,b}$.
To determine how $H_{n,b}(c/s)$ varies with $s=\sin(\alpha/2)$, we first derive a Ward identity for the integral \eqref{eq:I-nb}. 
We then use it to express the logarithmic derivative of $H_{n,b}(c/s)$ in terms of two moments.

\subsection{Ward identity}\label{sec:ward-tools}

Recall from \eqref{eq:notation} and \eqref{eq:A-nb} that $b=\beta/2$, $c=\sqrt{1-s^2}$, $L=c/s$ and $A_{n,b}=bn(n-1)+n$.
For $0<s\leq1$, let $\E_s$ denote expectation with respect to the probability
density on $[-1,1]^n$ obtained by dividing the integrand in \eqref{eq:I-nb}
by $I_{n,b}(c/s)$. Thus, for any integrable function $\Psi$,
\begin{equation}
 \E_s\Psi=\frac{1}{I_{n,b}(c/s)}
 \int_{[-1,1]^n}\Psi(x)\,|\Delta(x)|^{2b}
 \prod_{i=1}^n(1+L^2x_i^2)^{-A_{n,b}/n}\prod_{i=1}^n\dd x_i .
 \label{eq:um-density}
\end{equation}
In particular, when $s=1$ ($c=\sqrt{1-s^2}=0$), $\E_1$ denotes expectation with respect to the probability density $|\Delta(x)|^{2b}/I_{n,b}(0)$ on $[-1,1]^n$.

We introduce
\begin{equation}
 q_s(x)=s^2+c^2x^2=s^2(1+L^2x^2),
 \label{eq:q-s}
\end{equation}
and define the following differential operator by
\begin{equation}
  \partial_{\mathcal{W}}\Psi(x)
 :=\left.\frac{\dd}{\dd\varepsilon}
 \Psi\bigl(x_1+\varepsilon\mathcal{W}(x_1),\ldots,
           x_n+\varepsilon\mathcal{W}(x_n)\bigr)
 \right|_{\varepsilon=0}
 =\sum_{i=1}^n\mathcal{W}(x_i)\partial_{x_i}\Psi(x).
 \label{eq:ward-derivative}
\end{equation}
For a function $f\in C^1([-1,1])$, we also use the notation of divided difference
\begin{equation}
 f[x,z]=\frac{f(x)-f(z)}{x-z}\quad(x\ne z),\qquad f[x,x]=f'(x).
 \label{eq:divided-difference}
\end{equation}

\begin{proposition}[Ward identity]\label{prop:um-ward-identity}
Let $\mathcal W\in C^1([-1,1])$ vanish at both endpoints and let $\Psi\in C^1([-1,1]^n)$. 
For $b>0$, $n\geq1$ and $0<s\leq1$,
\begin{equation}
 \E_s\big[\partial_{\mathcal W}\Psi+\Psi\,\mathcal S_{\mathcal W}\big]=0,
 \label{eq:um-ward-identity}
\end{equation}
where, writing $q_i=q_s(x_i)$,
\begin{equation}
 \mathcal S_{\mathcal W}
 =\sum_{i=1}^n\mathcal W'(x_i)+2b\sum_{1\leq i<j\leq n}\mathcal W[x_i,x_j]
 -\frac{2A_{n,b}c^2}{n}\sum_{i=1}^n\frac{x_i\mathcal W(x_i)}{q_i}.
 \label{eq:um-ward-score}
\end{equation}
In particular, if $\mathcal W=q_s f$ with $f\in C^1([-1,1])$ and
$f(\pm1)=0$, then
\begin{equation}
 \mathcal S_{q_s f}
 =(1-b)\sum_{i=1}^n q_i f'(x_i)
 +b\sum_{i,j=1}^n(s^2+c^2x_i x_j)f[x_i,x_j].
 \label{eq:polynomial-score}
\end{equation}
\end{proposition}

\begin{proof}
For $t\in\R$, define the maps
\begin{equation}
 \phi_t(z)=z+t\mathcal W(z),\qquad
 \Phi_t(x)=\big(\phi_t(x_1),\ldots,\phi_t(x_n)\big).
\end{equation}

\medskip
\noindent\emph{We first claim that $\Phi_t$ is a $C^1$ diffeomorphism on $[-1,1]^n$ for all sufficiently small $|t|$.}
Since $\mathcal W(\pm1)=0$, we have $\phi_t(\pm1)=\pm1$ for every $t$. 
To ensure that $\phi_t$ is strictly increasing, we use the boundedness of $\mathcal W'$ on $[-1,1]$ to choose
$t_0>0$ such that $t_0\|\mathcal W'\|_\infty\leq1/2$.
Then for $|t|\leq t_0$ and every $z\in[-1,1]$,
\begin{equation}
 J_t(z):=\phi_t'(z)=1+t\mathcal W'(z),\qquad
 |J_t(z)-1|\leq |t|\|\mathcal W'\|_\infty\leq \tfrac12.
\end{equation}
Thus $1/2\leq J_t(z)\leq3/2$. Being continuous and strictly increasing
with fixed endpoints, $\phi_t$ maps $[-1,1]$ bijectively onto itself.
Its derivative never vanishes, so its inverse is also $C^1$.
Applying $\phi_t$ to each coordinate therefore gives a $C^1$ diffeomorphism $\Phi_t$ of $[-1,1]^n$ onto itself.

\medskip
\noindent\emph{Change of variables.}
Using the divided difference defined in \eqref{eq:divided-difference}, we write
\begin{equation}
 \phi_t(x)-\phi_t(z)=(x-z)D_t(x,z),\qquad
 D_t(x,z)=1+t\mathcal W[x,z].
\end{equation}
By \eqref{eq:divided-difference}, we have $D_t(x,x)=1+t\mathcal W'(x)=J_t(x)$.
For $x\ne z$, the mean value theorem gives
$$
 D_t(x,z)=\frac{\phi_t(x)-\phi_t(z)}{x-z}=\phi_t'(u)=J_t(u)
$$
for some $u$ between $x$ and $z$. Consequently,
$$
 \frac12\leq D_t(x,z)\leq\frac32,
 \qquad x,z\in[-1,1],\quad |t|\leq t_0.
$$
By the definition of the Vandermonde determinant and the positivity of $D_t$, we obtain
$$
 |\Delta(\Phi_t(x))|^{2b}=|\Delta(x)|^{2b}\prod_{i<j}D_t(x_i,x_j)^{2b}.
$$
Changing variables by $\Phi_t$ in \eqref{eq:um-density} now leads to
\begin{equation}
 \E_s\Psi=\E_s\!\left[\Psi(\Phi_t(x))\,G_t(x)\right],
 \label{eq:um-flow-change-of-variables}
\end{equation}
where
\begin{equation}
 G_t(x)=\prod_{i=1}^n J_t(x_i)
        \prod_{1\leq i<j\leq n}D_t(x_i,x_j)^{2b}
        \prod_{i=1}^n\left(\frac{q_i}{q_s(\phi_t(x_i))}\right)^{A_{n,b}/n}.
 \label{eq:um-flow-multiplier}
\end{equation}
The three products come from the Jacobian, the interaction and the weight, respectively. 

\medskip
\noindent\emph{Proof of \eqref{eq:um-ward-identity}.}
The left-hand side of \eqref{eq:um-flow-change-of-variables} is independent of $t$. 
To differentiate the right-hand side, observe that $J_t,D_t$ lie in $[1/2,3/2]$ and $q_s\geq s^2>0$. 
For fixed $n,b,s$, all the factors in \eqref{eq:um-flow-multiplier} and their $t$-derivatives are therefore bounded uniformly on $[-t_0,t_0]\times[-1,1]^n$. 
The same holds for $\Psi(\Phi_t(x))$ and its $t$-derivative. 
Thus differentiation under the expectation is justified for every $b>0$.
At $t=0$ we have $G_0=1$, and the chain rule together with \eqref{eq:ward-derivative} gives
$\left.\partial_t\Psi(\Phi_t(x))\right|_{t=0}=\partial_{\mathcal W}\Psi(x)$.
Since $q_i=q_s(x_i)$ is independent of $t$, we obtain, for $|t|<t_0$,
\begin{align*}
 \partial_t\log G_t(x)
 &=\partial_t\left[
   \sum_{i=1}^n\log J_t(x_i)
   +2b\sum_{1\leq i<j\leq n}\log D_t(x_i,x_j)
   +\frac{A_{n,b}}{n}\sum_{i=1}^n\log\frac{q_i}{q_s(\phi_t(x_i))}
   \right]\\
 &=\sum_{i=1}^n\frac{\partial_t J_t(x_i)}{J_t(x_i)}
   +2b\sum_{1\leq i<j\leq n}\frac{\partial_t D_t(x_i,x_j)}{D_t(x_i,x_j)}
   -\frac{A_{n,b}}{n}\sum_{i=1}^n
    \frac{q_s'(\phi_t(x_i))\,\partial_t\phi_t(x_i)}{q_s(\phi_t(x_i))}\\
 &=\sum_{i=1}^n\frac{\mathcal W'(x_i)}{J_t(x_i)}
   +2b\sum_{1\leq i<j\leq n}\frac{\mathcal W[x_i,x_j]}{D_t(x_i,x_j)}
   -\frac{A_{n,b}}{n}\sum_{i=1}^n
    \frac{q_s'(\phi_t(x_i))\,\mathcal W(x_i)}{q_s(\phi_t(x_i))}.
\end{align*}
Using $J_0(x_i)=D_0(x_i,x_j)=1$, $\phi_0(x_i)=x_i$ and $q_s'(x_i)=2c^2x_i$, we get
\begin{align*}
 \left.\partial_t G_t(x)\right|_{t=0}
 &=G_0(x)\left.\partial_t\log G_t(x)\right|_{t=0}
 =\left.\partial_t\log G_t(x)\right|_{t=0}\\
 &=\sum_{i=1}^n\mathcal W'(x_i)+2b\sum_{1\leq i<j\leq n}\mathcal W[x_i,x_j]
   -\frac{A_{n,b}}{n}\sum_{i=1}^n\frac{q_s'(x_i)\mathcal W(x_i)}{q_i}\\
 &=\sum_{i=1}^n\mathcal W'(x_i)+2b\sum_{1\leq i<j\leq n}\mathcal W[x_i,x_j]
   -\frac{2A_{n,b}c^2}{n}\sum_{i=1}^n\frac{x_i\mathcal W(x_i)}{q_i}\\
 &=\mathcal S_{\mathcal W}.
\end{align*}
Differentiating \eqref{eq:um-flow-change-of-variables} at $t=0$ and applying
the product rule, we obtain
\begin{align*}
 0
 &=\left.\frac{\dd}{\dd t}\E_s\!\left[\Psi(\Phi_t(x))\,G_t(x)\right]\right|_{t=0}\\
 &=\E_s\!\left[
   \left.\partial_t\bigl(\Psi(\Phi_t(x))\,G_t(x)\bigr)\right|_{t=0}
   \right]\\
 &=\E_s\!\left[
   \left.\partial_t\Psi(\Phi_t(x))\right|_{t=0}G_0(x)
   +\Psi(\Phi_0(x))\left.\partial_t G_t(x)\right|_{t=0}
   \right]\\
 &=\E_s\!\left[\partial_{\mathcal W}\Psi(x)+\Psi(x)\,\mathcal S_{\mathcal W}(x)\right],
\end{align*}
where the last equality uses $\Phi_0(x)=x$, $G_0(x)=1$ and the two derivatives computed above. 
This proves \eqref{eq:um-ward-identity}.

\medskip
\noindent\emph{Proof of \eqref{eq:polynomial-score}.}
We first write the sum over pairs in \eqref{eq:um-ward-score} as a sum over all $i,j$. 
By \eqref{eq:divided-difference}, the divided difference is symmetric and $\mathcal W[x_i,x_i]=\mathcal W'(x_i)$. 
Hence
\begin{equation}
 \sum_{i,j=1}^n\mathcal W[x_i,x_j]
 =\sum_{i=1}^n\mathcal W'(x_i)
  +2\sum_{1\leq i<j\leq n}\mathcal W[x_i,x_j].
 \label{eq:ward-pair-sum}
\end{equation}
Set $\mathcal W=q_s f$ in \eqref{eq:um-ward-score}. Using
\eqref{eq:ward-pair-sum} to rewrite the sum over pairs and
$\mathcal W(x_i)/q_i=f(x_i)$ to simplify the last term, we obtain
\begin{equation}
 \mathcal S_{q_s f}
 =(1-b)\sum_{i=1}^n(q_s f)'(x_i)
  +b\sum_{i,j=1}^n(q_s f)[x_i,x_j]
  -\frac{2A_{n,b}c^2}{n}\sum_{i=1}^n x_i f(x_i).
 \label{eq:ward-score-double-sum}
\end{equation}
To evaluate the divided difference, we use
\begin{equation}
 q_s(x)=s^2+c^2xz+c^2x(x-z),\qquad
 q_s(z)=s^2+c^2xz-c^2z(x-z).
 \label{eq:ward-q-split}
\end{equation}
For $x\ne z$, substituting \eqref{eq:ward-q-split} into the numerator
of the divided difference gives
\begin{align}
 (q_s f)[x,z]
 &=\frac{q_s(x)f(x)-q_s(z)f(z)}{x-z}\notag\\
 &=(s^2+c^2xz)\frac{f(x)-f(z)}{x-z}
   +c^2\bigl(xf(x)+zf(z)\bigr)\notag\\
 &=(s^2+c^2xz)f[x,z]+c^2\bigl(xf(x)+zf(z)\bigr).
 \label{eq:ward-product-difference}
\end{align}
By \eqref{eq:divided-difference}, the last line of
\eqref{eq:ward-product-difference} also holds for $x=z$, where it reduces
to the product rule
\begin{equation}
 (q_s f)'(x)=q_s(x)f'(x)+2c^2xf(x).
 \label{eq:ward-product-derivative}
\end{equation}
In the double sum, each of the two terms $x_i f(x_i)$ and $x_j f(x_j)$
is summed $n$ times over the other index. Hence
\begin{equation}
 \sum_{i,j=1}^n\bigl(x_i f(x_i)+x_j f(x_j)\bigr)
 =2n\sum_{i=1}^n x_i f(x_i).
 \label{eq:ward-linear-double-sum}
\end{equation}
In \eqref{eq:ward-score-double-sum}, we use \eqref{eq:ward-product-derivative}
to expand the first sum and \eqref{eq:ward-product-difference} to expand
the double sum. Applying \eqref{eq:ward-linear-double-sum} to the terms
containing $x_i f(x_i)+x_j f(x_j)$ gives
\begin{multline}
 \mathcal S_{q_s f}
 =(1-b)\sum_{i=1}^n q_i f'(x_i)
   +b\sum_{i,j=1}^n(s^2+c^2x_i x_j)f[x_i,x_j]\\
 +2c^2\left(1-b+bn-\frac{A_{n,b}}{n}\right)\sum_{i=1}^n x_i f(x_i).
 \label{eq:ward-score-expanded}
\end{multline}
By \eqref{eq:A-nb}, we have $A_{n,b}/n=1+b(n-1)$. The coefficient of
$\sum_{i=1}^n x_i f(x_i)$ in \eqref{eq:ward-score-expanded} therefore
vanishes, which proves~\eqref{eq:polynomial-score}.
\end{proof}

\subsection{A differential identity for the relative partition function}\label{sec:meso-differential}
For the first application of Proposition~\ref{prop:um-ward-identity}, we introduce the power sums
\begin{equation}
 P_k=\sum_{i=1}^n x_i^k,\qquad k\geq1.
 \label{def: P_k}
\end{equation}

\begin{proposition}[Differential identity]\label{prop:meso-differential-identity}
For every integer $n\geq1$ and every $b>0$, we have
\begin{equation}
 s\frac{\dd}{\dd s}\log H_{n,b}(c/s)
 =A_{n,b}+(b-1)\E_s P_2-b\E_s[P_1^2],
 \qquad 0<s<1.
 \label{eq:meso-H-derivative}
\end{equation}
\end{proposition}

\begin{proof}
We differentiate \eqref{eq:I-nb} with $x_1,\ldots,x_n$ fixed.
Since $L^2=s^{-2}-1$, we get from \eqref{eq:q-s} that
\begin{equation}
 s\partial_s\log(1+L^2x^2)=-\frac{2x^2}{q_s(x)}.
 \label{eq:meso-weight-log-derivative}
\end{equation}
Applying \eqref{eq:meso-weight-log-derivative} to each factor of the integrand of \eqref{eq:I-nb} gives
\begin{equation}
 \partial_s\prod_{j=1}^n(1+L^2x_j^2)^{-A_{n,b}/n}
 =\frac{2A_{n,b}}{ns}
  \left(\sum_{i=1}^n\frac{x_i^2}{q_s(x_i)}\right)
  \prod_{j=1}^n(1+L^2x_j^2)^{-A_{n,b}/n}.
 \label{eq:meso-weight-product-derivative}
\end{equation}
Fix $0<s_0<1$ and let $s_0\leq s<1$. Since $|x_i|\leq1$,
$$
 q_s(x_i)=x_i^2+s^2(1-x_i^2)\geq x_i^2,\qquad
 0\leq\frac{x_i^2}{q_s(x_i)}\leq1.
$$
As $|\Delta(x)|^{2b}$ is independent of $s$, we obtain
\begin{equation}
 0\leq\partial_s\!\left[
 |\Delta(x)|^{2b}\prod_{j=1}^n(1+L^2x_j^2)^{-A_{n,b}/n}
 \right]
 \leq\frac{2A_{n,b}}{s_0}|\Delta(x)|^{2b}.
 \label{eq:meso-integrand-derivative-bound}
\end{equation}
The upper bound in \eqref{eq:meso-integrand-derivative-bound} is independent
of $s$ and has integral $2A_{n,b}I_{n,b}(0)/s_0<\infty$ over $[-1,1]^n$.
Since $s_0$ is arbitrary, dominated convergence justifies differentiation
under the integral sign for every $0<s<1$. Using
\eqref{eq:meso-weight-product-derivative} and \eqref{eq:um-density}, we obtain
\begin{equation}
 s\partial_s\log H_{n,b}(c/s)
 =\frac{2A_{n,b}}{n}\E_s\sum_{i=1}^n\frac{x_i^2}{q_i},
 \qquad q_i=q_s(x_i).
 \label{eq:meso-H-integral-derivative}
\end{equation}
To express the expectation in \eqref{eq:meso-H-integral-derivative} in terms of $P_1$ and $P_2$, we take
$$
 \mathcal W(x)=x(1-x^2),\qquad \Psi=1.
$$
We evaluate the three terms in \eqref{eq:um-ward-score} in turn.
For the first term, \eqref{def: P_k} gives
\begin{equation}
 \sum_{i=1}^n\mathcal W'(x_i)
 =\sum_{i=1}^n(1-3x_i^2)=n-3P_2.
 \label{eq:meso-cubic-derivative}
\end{equation}
For the second term, we first sum over all ordered pairs. By
\eqref{eq:divided-difference}, $\mathcal W[x,z]=1-x^2-xz-z^2$ for all
$x,z\in[-1,1]$, including $x=z$. Since
$\sum_{i,j=1}^n x_i^2=\sum_{i,j=1}^n x_j^2=nP_2$ and
$\sum_{i,j=1}^n x_i x_j=P_1^2$, we have
\begin{equation}
 \sum_{i,j=1}^n\mathcal W[x_i,x_j]
 =\sum_{i,j=1}^n(1-x_i^2-x_ix_j-x_j^2)
 =n^2-2nP_2-P_1^2.
 \label{eq:meso-cubic-double-sum}
\end{equation}
Subtracting the contribution \eqref{eq:meso-cubic-derivative} from \eqref{eq:meso-cubic-double-sum} and using \eqref{eq:ward-pair-sum}, we get
\begin{align}
 2b\sum_{1\leq i<j\leq n}\mathcal W[x_i,x_j]
 &=b\bigl(n^2-2nP_2-P_1^2\bigr)-b(n-3P_2)\notag\\
 &=b\bigl(n(n-1)-(2n-3)P_2-P_1^2\bigr).
 \label{eq:meso-cubic-pair-sum}
\end{align}
For the last term, $c^2x_i\mathcal W(x_i)=x_i^2(1-q_i)$ gives
\begin{align}
 -\frac{2A_{n,b}c^2}{n}\sum_{i=1}^n\frac{x_i\mathcal W(x_i)}{q_i}
 =-\frac{2A_{n,b}}{n}\sum_{i=1}^n
   \left(\frac{x_i^2}{q_i}-x_i^2\right)
   =\frac{2A_{n,b}}{n}P_2
   -\frac{2A_{n,b}}{n}\sum_{i=1}^n\frac{x_i^2}{q_i}.
 \label{eq:meso-cubic-weight}
\end{align}
Substituting \eqref{eq:meso-cubic-derivative}, \eqref{eq:meso-cubic-pair-sum} and \eqref{eq:meso-cubic-weight} into \eqref{eq:um-ward-score}, we obtain
\begin{equation}
 \mathcal S_{\mathcal W}
 =A_{n,b}+(b-1)P_2-bP_1^2
 -\frac{2A_{n,b}}{n}\sum_{i=1}^n\frac{x_i^2}{q_i}.
 \label{eq:meso-cubic-score}
\end{equation}
Since $\mathcal W(\pm1)=0$ and $\partial_{\mathcal W}1=0$, we can apply the Ward identity \eqref{eq:um-ward-identity} with $\Psi=1$.
Taking expectations in \eqref{eq:meso-cubic-score}, we get
\begin{align*}
 0&=\E_s\mathcal S_{\mathcal W}\\
  &=A_{n,b}+(b-1)\E_s P_2-b\E_s[P_1^2]
    -\frac{2A_{n,b}}{n}\E_s\sum_{i=1}^n\frac{x_i^2}{q_i}\\
  &=A_{n,b}+(b-1)\E_s P_2-b\E_s[P_1^2]
    -s\frac{\dd}{\dd s}\log H_{n,b}(c/s).
\end{align*}
Recalling \eqref{eq:meso-H-integral-derivative}, we finally prove \eqref{eq:meso-H-derivative}.
\end{proof}

\section{Asymptotic analysis by Ward identities}\label{sec:moment-estimates}
In view of \eqref{eq:meso-H-derivative}, it remains to determine the asymptotic behavior of $\E_s[P_1^2]$ and $\E_s P_2$. 
To this end, we apply the Ward identity \eqref{eq:um-ward-identity} with polynomial vector fields $\mathcal W$ and smooth multipliers $\Psi$.

\subsection{Two exact moment equations}\label{sec:ward-centers}
Set $v(x)=q_s(x)(1-x^2)$. 
To compute $\mathcal S_v$, take $f(x)=1-x^2$ in \eqref{eq:polynomial-score}. 
Then $f'(x)=-2x$ and $f[x,z]=-x-z$.
Introduce
\begin{equation}
 U:=\sum_{i=1}^n q_i=ns^2+c^2P_2,\qquad
 Q:=\sum_{i=1}^n x_iq_i=s^2P_1+c^2P_3.
 \label{eq:weighted-sums}
\end{equation}
By symmetry in $i$ and $j$, we have
$$
 \sum_{i,j=1}^n(s^2+c^2x_ix_j)(x_i+x_j)
 =2ns^2P_1+2c^2P_1P_2=2UP_1.
$$
Thus it follows from \eqref{eq:polynomial-score} and \eqref{eq:weighted-sums} that
\begin{equation}
 \mathcal S_v=-2bUP_1+2(b-1)Q.
 \label{eq:um-score-zero}
\end{equation}
To obtain $P_1^2$ from the term $-2bUP_1$ in \eqref{eq:um-score-zero}, we take $\mathcal W=v$ and $\Psi=P_1$ in \eqref{eq:um-ward-identity}.
By \eqref{eq:ward-derivative},
\begin{equation}
 \partial_v P_1=\sum_{i=1}^n v(x_i)=:V.
 \label{eq:V-definition}
\end{equation}
The Ward identity now gives
$$
 0=\E_s[V+P_1\mathcal S_v]
  =\E_s[V-2bUP_1^2+2(b-1)P_1Q],
$$
and hence
\begin{equation}
 2b\E_s[UP_1^2]=\E_s V+2(b-1)\E_s[P_1Q].
 \label{eq:ward-observable-direction}
\end{equation}

Since $U=ns^2+c^2P_2$, the left-hand side of \eqref{eq:ward-observable-direction} involves both $P_1^2$ and $P_2$ for $s<1$.
To obtain an equation for $P_2$, we take $\mathcal W=xv$ and $\Psi=1$ in \eqref{eq:um-ward-identity}, which gives $\E_s\mathcal S_{xv}=0$.
For $f(x)=x(1-x^2)$ in \eqref{eq:polynomial-score}, we have
$f[x,z]=1-x^2-xz-z^2$ and, by \eqref{eq:weighted-sums} and \eqref{eq:V-definition},
$$
 \sum_{i=1}^n q_i f'(x_i)=\sum_{i=1}^n q_i(1-3x_i^2)=3V-2U.
$$
The two parts of the double sum in \eqref{eq:polynomial-score} are, respectively,
\begin{align*}
 & s^2\sum_{i,j=1}^n f[x_i,x_j]=s^2(n^2-2nP_2-P_1^2),\\
 & c^2\sum_{i,j=1}^n x_i x_j f[x_i,x_j]=c^2(P_1^2-2P_1P_3-P_2^2).
\end{align*}
Combining these sums in \eqref{eq:polynomial-score} and
using the expression for $Q$ in \eqref{eq:weighted-sums}, we obtain
\begin{equation}
 \mathcal S_{xv}
 =b\big((ns)^2-2ns^2P_2-c^2P_2^2\big)
   +b(P_1^2-2P_1 Q)+(b-1)(2U-3V).
 \label{eq:um-score-one}
\end{equation}
Using \eqref{eq:weighted-sums}, we have
\begin{equation}
 \begin{aligned}
  (ns)^2-2ns^2P_2-c^2P_2^2
  &=[ns-(1+s)P_2][ns+(1-s)P_2]\\
  &=-(ns+U)\left(P_2-\frac{ns}{1+s}\right),
 \end{aligned}
 \label{eq:um-P2-factorization}
\end{equation}
where we have used $c^2=1-s^2$ and \eqref{eq:weighted-sums} for the second equality.
We set
\begin{equation}
 \eta:=P_2-\frac{ns}{1+s},
 \label{eq:um-notation}
\end{equation}
so that, by \eqref{eq:weighted-sums},
\begin{equation}
 U=ns^2+c^2\left(\eta+\frac{ns}{1+s}\right)=ns+c^2\eta.
 \label{eq:um-U-eta}
\end{equation}
Taking expectations in \eqref{eq:um-score-one}
and using $\E_s\mathcal S_{xv}=0$ gives
\begin{equation}
 b\E_s[(ns+U)\eta]=(b-1)\E_s[2U-3V]+b\E_s[P_1^2-2P_1Q].
 \label{eq:two-ward-equations}
\end{equation}

By \eqref{eq:um-U-eta},
$$
 UP_1^2=ns\,P_1^2+c^2\eta P_1^2,\qquad
 (ns+U)\eta=2ns\eta+c^2\eta^2.
$$
Substituting these expressions into \eqref{eq:ward-observable-direction}
and \eqref{eq:two-ward-equations}, respectively, we obtain the following
two exact moment equations
\begin{align}
 &2bns\,\E_s[P_1^2]=\E_s V+2(b-1)\E_s[P_1Q]-2bc^2\E_s[\eta P_1^2],
 \label{eq:meso-ward-P1}\\
 &2bns\,\E_s\eta=(b-1)\E_s[2U-3V]+b\E_s[P_1^2-2P_1Q]-bc^2\E_s\eta^2.
 \label{eq:ward-eta-mean}
\end{align}

Write $\|X\|_p=(\E_s|X|^p)^{1/p}$. For the mixed moments in
\eqref{eq:meso-ward-P1} and \eqref{eq:ward-eta-mean}, the Cauchy--Schwarz inequality gives
\begin{align}
 |\E_s[\eta P_1^2]|&\leq\E_s|\eta P_1^2|\leq\|\eta\|_2\|P_1^2\|_2
                  =\|\eta\|_2\|P_1\|_4^2,
 \label{eq:cs-eta-P1-square}\\
 |\E_s[P_1Q]|&\leq\E_s|P_1Q|\leq\|P_1\|_2\|Q\|_2
             \leq\|P_1\|_4\|Q\|_2.
 \label{eq:cs-P1Q}
\end{align}
In the next subsection, we will prove that
$\|P_1\|_4$, $\|\eta\|_2$ and $\|Q\|_2$ are uniformly
bounded for $ns\geq1$.
Together with \eqref{eq:cs-eta-P1-square} and \eqref{eq:cs-P1Q}, these bounds imply that
\[
 \E_s|P_1Q|+\E_s|\eta P_1^2|
 +\E_s[P_1^2]+\E_s[\eta^2]=O_b(1).
\]
Moreover, by \eqref{eq:um-U-eta},
\[
 |\E_s U-ns|=c^2|\E_s\eta|
 \leq\|\eta\|_2=O_b(1).
\]
Consequently, \eqref{eq:meso-ward-P1} and \eqref{eq:ward-eta-mean} reduce to
\begin{align*}
 &2bns\,\E_s[P_1^2]=\E_s V+O_b(1),\\
 &2bns\,\E_s\eta=(b-1)(2ns-3\E_s V)+O_b(1).
\end{align*}
It remains to determine $\E_s V$ up to an additive $O_b(1)$.

\subsection{Uniform bounds for the fluctuation terms}\label{sec:uniform-moments}

\begin{lemma}\label{lem:um-fourth-moments}
Fix $b>0$. Uniformly for $n\geq1$ and $0<s\leq1$ with $ns\geq1$, we have
\begin{align}
 &\E_s V=\frac12\E_s U+O_b(1)=\frac{ns}{2}+O_b(1),\label{eq:ward-equilibrium-sums}\\
 &\|P_1\|_4+\|\eta\|_2+\|Q\|_2\leq C_b, \label{eq:um-fourth-moment-bound}
\end{align}
where $C_b$ is some constant depending only on $b$.
\end{lemma}

\begin{proof}
Throughout the proof, $C_b$ depends only on $b$ and may change from line to line. 
Recall that $q_i=q_s(x_i)$ and $v(x)=q_s(x)(1-x^2)$.
Since $x^2\leq q_s(x)\leq1$ on $[-1,1]$ by \eqref{eq:q-s}, the definitions
in \eqref{eq:weighted-sums} and \eqref{eq:V-definition} give
\begin{align}
 0\leq P_2&=\sum_{i=1}^n x_i^2\leq\sum_{i=1}^n q_i=U,
 \label{eq:um-P2-bound}\\
 0\leq V&=\sum_{i=1}^n q_i(1-x_i^2)\leq U,
 \label{eq:um-V-bound}\\
 |Q|&=\left|\sum_{i=1}^n x_iq_i\right|
       \leq\sum_{i=1}^n |x_i|q_i\leq U.
 \label{eq:um-Q-bound}
\end{align}
For fixed $n$ and $s>0$, we get from \eqref{eq:weighted-sums} that $U\geq ns^2>0$.
Thus all the multipliers $\Psi$ used below, belong to $C^1([-1,1]^n)$ as required by Proposition~\ref{prop:um-ward-identity}.
Each $\mathcal W\in\{v,xv,q_sv,xq_sv\}$ below satisfies $\mathcal W(\pm1)=0$ and $|\mathcal W(x)|\leq q_s(x)$.
By \eqref{eq:ward-derivative}, \eqref{eq:um-notation} and \eqref{eq:um-U-eta},
\begin{align}
 |\partial_{\mathcal W}\eta|
 &=\left|2\sum_{i=1}^n x_i\mathcal W(x_i)\right|
 \leq 2\sum_{i=1}^n |x_i|q_i\leq 2U,
 \label{eq:um-derivative-eta-bound}\\
 |\partial_{\mathcal W}U|&=c^2|\partial_{\mathcal W}\eta|\leq 2U.
 \label{eq:um-derivative-U-bound}
\end{align}

\medskip
\noindent\emph{The fourth moment of $P_1$.}
We first estimate $\|P_1\|_4$ since it appears in both bounds
\eqref{eq:cs-eta-P1-square} and \eqref{eq:cs-P1Q} for the mixed moments.
In \eqref{eq:um-score-zero}, multiplying $-2bUP_1$ by $P_1^3/U$ gives $-2bP_1^4$. 
We therefore take $\mathcal W=v$ and $\Psi=P_1^3/U$ in the Ward identity \eqref{eq:um-ward-identity}.
It is seen from \eqref{eq:V-definition} that
\begin{equation}
 \partial_v\!\left(\frac{P_1^3}{U}\right)
 =3P_1^2\frac{V}{U}-\frac{P_1^3}{U^2}\partial_v U.
 \label{eq:fourth-v-derivative}
\end{equation}
Substituting \eqref{eq:fourth-v-derivative} and \eqref{eq:um-score-zero}
into \eqref{eq:um-ward-identity} gives
\begin{equation}
 2b\E_s[P_1^4]
 =\E_s\!\left[P_1^2\left(3\frac VU
       -\frac{P_1}{U}\frac{\partial_v U}{U}
       +2(b-1)P_1\frac QU\right)\right].
 \label{eq:ward-v-multiplier}
\end{equation}
By \eqref{eq:um-V-bound}, \eqref{eq:um-Q-bound} and \eqref{eq:um-derivative-U-bound}, the ratios $V/U\leq 1$, $|Q|/U\leq 1$ and $|\partial_v U|/U\leq 2$, respectively.
Applying Cauchy--Schwarz inequality to the product in \eqref{eq:ward-v-multiplier}, we obtain
\begin{equation}
 2b\|P_1\|_4^4
 \leq\|P_1\|_4^2
 \left(3+2\left\|\frac{P_1}{U}\right\|_2+2|b-1|\,\|P_1\|_2\right).
 \label{eq:fourth-norm-inequality}
\end{equation}
Since $\|P_1\|_2\leq\|P_1\|_4$, it suffices to bound $\|P_1/U\|_2$ in \eqref{eq:fourth-norm-inequality}. 
The term $bP_1^2$ in \eqref{eq:um-score-one} suggests estimating $\E_s[P_1^2/U^2]$ through $\E_s[\mathcal S_{xv}/U^2]$.

Using \eqref{eq:weighted-sums}, \eqref{eq:um-P2-bound} and \eqref{eq:um-Q-bound}, we have
\begin{align}
 &2ns^2P_2+c^2P_2^2=(ns^2+U)P_2\leq2U^2, \label{eq:fourth-P2-bound}\\
 &P_1^2-2P_1Q=\tfrac12P_1^2+\tfrac12(P_1-2Q)^2-2Q^2\geq\tfrac12P_1^2-2U^2.\label{eq:fourth-P1Q-bounds}
\end{align}
Since $0\leq V\leq U$ implies $|2U-3V|\leq2U$,
\eqref{eq:um-score-one} and \eqref{eq:fourth-P2-bound}--\eqref{eq:fourth-P1Q-bounds}
yield
\begin{equation}
 \mathcal S_{xv}\geq b(ns)^2+\tfrac b2 P_1^2-4bU^2-2|b-1|U.
 \label{eq:xv-score-lower}
\end{equation}
We now apply \eqref{eq:um-ward-identity} with $\mathcal W=xv$ and $\Psi=U^{-2}$. 
Since $x_i^2\leq q_i$ and $0\leq v(x_i)\leq q_i$, we get from \eqref{eq:ward-derivative} and \eqref{eq:weighted-sums} that
\begin{equation}
 -\partial_{xv}(U^{-2})
 =\frac{4c^2}{U^3}\sum_{i=1}^n x_i^2v(x_i)
 \leq\frac{4}{U^3}\sum_{i=1}^n q_i^2\leq\frac4U.
 \label{eq:fourth-xv-derivative}
\end{equation}
The Ward identity and \eqref{eq:fourth-xv-derivative} give
\begin{equation}
 \E_s\!\left[\frac{\mathcal S_{xv}}{U^2}\right]
 =-\E_s[\partial_{xv}(U^{-2})]\leq4\E_s[1/U].
 \label{eq:ward-inverse-square}
\end{equation}
Dividing \eqref{eq:xv-score-lower} by $U^2$, taking expectations and using \eqref{eq:ward-inverse-square}, we obtain
\begin{align}
 \frac b2\left\|\frac{P_1}U\right\|_2^2
 &\leq 4b+\E_s\!\left[\frac{4+2|b-1|}{U}-\frac{b(ns)^2}{U^2}\right]\notag\\
 &\leq4b+\E_s\left[-b\left(\frac1U-\frac{4+2|b-1|}{2b}\right)^2+\frac{(4+2|b-1|)^2}{4b}\right]
 \leq 4b+\frac{(4+2|b-1|)^2}{4b},
 \label{eq:fourth-xv}
\end{align}
where we additionally used $ns\geq1$ for the second inequality.

Using \eqref{eq:fourth-xv} and $\|P_1\|_2\leq\|P_1\|_4$ in
\eqref{eq:fourth-norm-inequality}, we obtain
\[
 2b\|P_1\|_4^4
 \leq \|P_1\|_4^2\bigl(C_b+2|b-1|\|P_1\|_4\bigr)
 \leq C_b\|P_1\|_4^2+b\|P_1\|_4^4,
\]
where the last step uses Young's inequality $2|b-1|\|P_1\|_4\leq b\|P_1\|_4^2+(b-1)^2/b$.
Consequently,
\begin{equation}
 \|P_1\|_2\leq\|P_1\|_4\leq C_b.
 \label{eq:um-P1-fourth}
\end{equation}
We have now bounded $\E_s[P_1^2]$ on the right of \eqref{eq:ward-eta-mean}.

\medskip
\noindent\emph{The terms involving $\eta$.}
By \eqref{eq:um-P1-fourth}, a bound on $\|\eta\|_2$ will control both $\E_s[\eta^2]$ in \eqref{eq:ward-eta-mean} and $\E_s[\eta P_1^2]$ in \eqref{eq:meso-ward-P1}.

Using \eqref{eq:um-P2-factorization}--\eqref{eq:um-notation}, we can rewrite \eqref{eq:um-score-one} in the form
\begin{equation}
 \mathcal S_{xv}=-b(ns+U)\eta+b(P_1^2-2P_1Q)+(b-1)(2U-3V).
 \label{eq:score-one-bounds}
\end{equation}
After division by $ns+U$, the first term is $-b\eta$.
For the mixed term we only need $|Q|/(ns+U)\leq1$ by \eqref{eq:um-Q-bound}. 
Using also $ns\geq1$, $|2U-3V|\leq2U$ and \eqref{eq:um-P1-fourth}, we obtain
\begin{equation}
 \left\|\frac{\mathcal S_{xv}}{ns+U}+b\eta\right\|_2
 \leq b\|P_1\|_4^2+2b\|P_1\|_2+2|b-1|\leq C_b.
 \label{eq:eta-score-bound}
\end{equation}
Now we take $\mathcal W=xv$ and $\Psi=\eta/(ns+U)$ in \eqref{eq:um-ward-identity}, which leads to
\begin{equation}
 b\E_s[\eta^2]
 =\E_s\!\left[\partial_{xv}\!\left(\frac{\eta}{ns+U}\right)
   +\eta\left(\frac{\mathcal S_{xv}}{ns+U}+b\eta\right)\right].
 \label{eq:eta-ward}
\end{equation}
By \eqref{eq:um-U-eta}, $\partial_{xv}U=c^2\partial_{xv}\eta$ and $ns+U-c^2\eta=2ns$. 
Combining \eqref{eq:um-derivative-eta-bound}, we get
\begin{equation}
 \left|\partial_{xv}\!\left(\frac{\eta}{ns+U}\right)\right|
 =\frac{2ns\,|\partial_{xv}\eta|}{(ns+U)^2}
 \leq\frac{4ns\,U}{(ns+U)^2}\leq1.
 \label{eq:eta-derivative}
\end{equation}
Applying Cauchy--Schwarz to the second term in \eqref{eq:eta-ward}
and using \eqref{eq:eta-score-bound} and \eqref{eq:eta-derivative}, we obtain
\begin{equation}
 b\|\eta\|_2^2\leq1+\|\eta\|_2
 \left\|\frac{\mathcal S_{xv}}{ns+U}+b\eta\right\|_2
 \leq 1+C_b\|\eta\|_2.
 \label{eq:eta-second-estimate}
\end{equation}
Applying Young's inequality
$C_b\|\eta\|_2\leq \frac b2\|\eta\|_2^2+\frac{C_b^2}{2b}$
in \eqref{eq:eta-second-estimate} gives
$\frac b2\|\eta\|_2^2\leq 1+\frac{C_b^2}{2b}$, hence $\|\eta\|_2\leq C_b$.
In particular, Cauchy--Schwarz and \eqref{eq:um-U-eta} give
\begin{align}
 &|\E_s[\eta P_1^2]|\leq\|\eta\|_2\|P_1\|_4^2\leq C_b,
 \label{eq:eta-second}\\
 &|\E_s U-ns|=c^2|\E_s\eta|\leq\|\eta\|_2\leq C_b.
 \label{eq:um-mean-U}
\end{align}

\medskip
\noindent\emph{The mixed moment $\E_s[P_1Q]$.}
By Cauchy--Schwarz inequality and \eqref{eq:um-P1-fourth}, it suffices to bound $\|Q\|_2$. 
We seek an analogue of \eqref{eq:um-score-zero} with $-2bUQ$ in place of $-2bUP_1$. 
By \eqref{eq:weighted-sums},
\begin{equation}
 \sum_{i,j=1}^n q_iq_j(-x_i-x_j)
 =-2\left(\sum_{i=1}^n q_i\right)\left(\sum_{j=1}^n x_jq_j\right)
 =-2UQ.
 \label{eq:weighted-odd-sum}
\end{equation}
Here $-x_i-x_j$ is the divided difference of $1-x^2$.
We next show how to obtain the weights $q_iq_j$ in
\eqref{eq:weighted-odd-sum}. The same weights will allow us to
estimate $\E_s V$.

Let $f\in C^1([-1,1])$ satisfy $f(\pm1)=0$, and apply \eqref{eq:polynomial-score} with $f$ replaced by $q_s f$.
For $x\ne z$, we use \eqref{eq:ward-q-split} to calculate
\begin{align}
 &(s^2+c^2xz)(q_s f)[x,z]-q_s(x)q_s(z)f[x,z]\notag\\
 &\quad=\frac{q_s(x)f(x)(s^2+c^2xz-q_s(z))
             -q_s(z)f(z)(s^2+c^2xz-q_s(x))}{x-z}\notag\\
 &\quad=c^2\big(zq_s(x)f(x)+xq_s(z)f(z)\big).
 \label{eq:weighted-q-product}
\end{align}
By continuity, \eqref{eq:weighted-q-product} also holds for $x=z$.
When we sum \eqref{eq:weighted-q-product} over $1\leq i,j\leq n$
with $x=x_i$ and $z=x_j$, each term in the last line contributes
$c^2P_1\sum_{i=1}^n q_i f(x_i)$. Thus \eqref{eq:polynomial-score} becomes
\begin{equation}
 \mathcal S_{q_s^2 f}
 =b\sum_{i,j=1}^n q_iq_j f[x_i,x_j]
 +2bc^2P_1\sum_{i=1}^n q_i f(x_i)
 +(1-b)\sum_{i=1}^n q_i(q_s f)'(x_i).
 \label{eq:weighted-divided-difference}
\end{equation}
For both $f(x)=1-x^2$ and $f(x)=x(1-x^2)$ we have
$|f|\leq1$ and $|f'|\leq2$ on $[-1,1]$. Since $|q_s'|\leq2$ and
$q_s\leq1$, it follows that $|(q_s f)'|\leq4$. The two single sums
in \eqref{eq:weighted-divided-difference} are then bounded in absolute
value by $U$ and $4U$, respectively. Dividing by $U$ and applying
\eqref{eq:um-P1-fourth}, we obtain
\begin{equation}
 \left\|\frac{\mathcal S_{q_s^2 f}}{U}
       -\frac bU\sum_{i,j=1}^n q_iq_j f[x_i,x_j]\right\|_2
 \leq 2b\|P_1\|_2+4|1-b|\leq C_b.
 \label{eq:weighted-score-error}
\end{equation}

For $f(x)=1-x^2$ we have $q_s^2 f=q_s v$.
The double sum in \eqref{eq:weighted-score-error} is $-2UQ$ by \eqref{eq:weighted-odd-sum}, so
\begin{equation}
 \left\|\frac{\mathcal S_{q_s v}}U+2bQ\right\|_2\leq C_b.
 \label{eq:Q-score-bound}
\end{equation}
The estimate \eqref{eq:Q-score-bound} plays the same role for $Q$ as \eqref{eq:eta-score-bound} does for $\eta$. 
To obtain $-2bQ^2$ from $-2bUQ$, we take $\mathcal W=q_s v$ and $\Psi=Q/U$ in \eqref{eq:um-ward-identity}, which shows that
\begin{equation}
 2b\E_s[Q^2]=\E_s\!\left[\partial_{q_s v}\!\left(\frac QU\right)
       +Q\left(\frac{\mathcal S_{q_s v}}U+2bQ\right)\right].
 \label{eq:weighted-odd-score}
\end{equation}
Differentiating $Q$ in \eqref{eq:weighted-sums} by \eqref{eq:ward-derivative} and using $0\leq v(x_i)\leq1$ and $s^2+3c^2x_i^2\leq3$, we get
\begin{equation}
 0\leq\partial_{q_s v}Q
 =\sum_{i=1}^n q_i v(x_i)(s^2+3c^2x_i^2)\leq3U.
 \label{eq:Q-derivative}
\end{equation}
Now using \eqref{eq:um-Q-bound} and \eqref{eq:um-derivative-U-bound} yield
\begin{equation}
 \left|\partial_{q_s v}\!\left(\frac QU\right)\right|
 \leq\frac{|\partial_{q_s v}Q|}U+\frac{|Q|\,|\partial_{q_s v}U|}{U^2}
 \leq3+2=5.
 \label{eq:Q-ratio-derivative}
\end{equation}
Again using Cauchy-Schwarz inequality to \eqref{eq:weighted-odd-score}, we get from \eqref{eq:Q-ratio-derivative} and \eqref{eq:Q-score-bound} that
\begin{equation}
 2b\|Q\|_2^2\leq5+\|Q\|_2
 \left\|\frac{\mathcal S_{q_s v}}U+2bQ\right\|_2
 \leq5+C_b\|Q\|_2.
 \label{eq:Q-second-estimate}
\end{equation}
Applying Young's inequality
$C_b\|Q\|_2\leq b\|Q\|_2^2+\frac{C_b^2}{4b}$
in \eqref{eq:Q-second-estimate} gives
$b\|Q\|_2^2\leq 5+\frac{C_b^2}{4b}$, hence $\|Q\|_2\leq C_b$.
Together with the bounds on $\|P_1\|_4$ and $\|\eta\|_2$, this proves
\eqref{eq:um-fourth-moment-bound}. In particular,
\begin{equation}
 |\E_s[P_1Q]|\leq\|P_1\|_2\|Q\|_2\leq C_b.
 \label{eq:um-P1Q-mixed}
\end{equation}

\medskip
\noindent\emph{The expectation of $V$.}
With both mixed moments bounded by \eqref{eq:eta-second} and \eqref{eq:um-P1Q-mixed}, the only quantity still to be determined on the right-hand sides of \eqref{eq:meso-ward-P1} and \eqref{eq:ward-eta-mean} is $\E_s V$.
Since $\E_s U=ns+O_b(1)$ by \eqref{eq:um-mean-U}, it is sufficient to prove that $\E_s[2V-U]=O_b(1)$.

By \eqref{eq:weighted-sums} and \eqref{eq:V-definition}, $2V-U=U-2\sum_{i=1}^n q_i x_i^2$.
To recover the sum of squares, we use $f(x)=x(1-x^2)$ in \eqref{eq:weighted-score-error}. 
The divided difference $f[x,z]=1-x^2-xz-z^2$ gives
\begin{equation}
 \sum_{i,j=1}^n q_iq_j f[x_i,x_j]
 =U^2-2U\sum_{i=1}^n q_i x_i^2-Q^2
 =U(2V-U)-Q^2.
 \label{eq:weighted-even-sum}
\end{equation}
Here $q_s^2 f=xq_s v$. 
Since $Q^2/U\leq |Q|$ by \eqref{eq:um-Q-bound}, then \eqref{eq:weighted-score-error} and \eqref{eq:weighted-even-sum} imply
\begin{equation}
 \left\|\frac{\mathcal S_{xq_s v}}U-b(2V-U)\right\|_2
 \leq C_b+b\left\|\frac{Q^2}{U}\right\|_2
 \leq C_b+b\|Q\|_2\leq C_b.
 \label{eq:weighted-even-score}
\end{equation}
To estimate the expectation of $\mathcal S_{xq_s v}/U$, we apply \eqref{eq:um-ward-identity} with $\mathcal W=xq_s v$ and $\Psi=1/U$.
Thus
\begin{equation}
 \E_s\!\left[\frac{\mathcal S_{xq_s v}}U\right]
 =-\E_s\!\left[\partial_{xq_s v}\!\left(\frac1U\right)\right].
 \label{eq:V-ward}
\end{equation}
By \eqref{eq:ward-derivative}, $v(x_i)\leq q_i$ and $\sum_{i=1}^n q_i^2\leq U^2$, we have
\begin{equation}
 0\leq-\partial_{xq_s v}\!\left(\frac1U\right)
 =\frac{2c^2}{U^2}\sum_{i=1}^n x_i^2 q_i v(x_i)
 \leq\frac{2}{U^2}\sum_{i=1}^n q_i^2\leq2.
 \label{eq:V-inverse-derivative}
\end{equation}
Since $|\E_s X|\leq\|X\|_2$, it follows from \eqref{eq:weighted-even-score}--\eqref{eq:V-inverse-derivative} that
\begin{equation}
 b|\E_s[2V-U]|
 \leq \left|\E_s\!\left[\frac{\mathcal S_{xq_s v}}U\right]\right|
 +\left\|\frac{\mathcal S_{xq_s v}}U-b(2V-U)\right\|_2
 \leq 2+C_b.
 \label{eq:V-mean-error}
\end{equation}
Together with \eqref{eq:um-mean-U}, this proves
$\E_s V=\tfrac12\E_s U+O_b(1)=ns/2+O_b(1)$, as claimed in
\eqref{eq:ward-equilibrium-sums}.
\end{proof}

\subsection{Proof of Theorem~\ref{thm:main}}\label{sec:meso-proof}
With the aid of Lemma~\ref{lem:um-fourth-moments}, we can prove the following proposition.
\begin{proposition}\label{prop:meso-refined-moments}
Fix $b>0$. Uniformly for $n\geq1$ and $0<s\leq1$ with $ns\geq1$,
\begin{align}
 &\E_s[P_1^2]=\frac{1}{4b}+O_b\big((ns)^{-1}\big),\label{eq:meso-mean-variance}\\
 &\E_s P_2=\frac{ns}{1+s}+\frac{b-1}{4b}+O_b\big((ns)^{-1}\big).\label{eq:meso-moments-for-integration}
\end{align}
\end{proposition}

\begin{proof}
By \eqref{eq:ward-equilibrium-sums} in Lemma~\ref{lem:um-fourth-moments},
$\E_s U=ns+O_b(1)$ and $\E_s V=ns/2+O_b(1)$. Hence
$$
 \E_s[2U-3V]=2ns-\frac{3ns}{2}+O_b(1)=\frac{ns}{2}+O_b(1).
$$
Moreover, by \eqref{eq:um-fourth-moment-bound} and Cauchy--Schwarz inequality, we have
\[
 \E_s\eta^2+\E_s P_1^2+\E_s|P_1Q|+\E_s|\eta P_1^2|\leq C_b.
\]
It follows from \eqref{eq:meso-ward-P1} and \eqref{eq:ward-eta-mean} that
\[
 2bns\,\E_s[P_1^2]=\frac{ns}{2}+O_b(1),\qquad
 2bns\,\E_s\eta=(b-1)\frac{ns}{2}+O_b(1).
\]
Dividing by $2bns$ and recalling \eqref{eq:um-notation} proves the proposition.
\end{proof}

Now we are ready to prove Theorem~\ref{thm:main}.
\begin{proof}[Proof of Theorem~\ref{thm:main}]
Substituting \eqref{eq:meso-mean-variance} and
\eqref{eq:meso-moments-for-integration} into
\eqref{eq:meso-H-derivative}, we obtain
\begin{align}
 s\frac{\dd}{\dd s}\log H_{n,b}(c/s)
 &=A_{n,b}+(b-1)\frac{ns}{1+s}
 +\frac{(b-1)^2}{4b}-\frac14+O_b\big((ns)^{-1}\big)\notag\\
 &=bn^2-\frac{(b-1)n}{1+s}+\gamma_\beta+O_b\big((ns)^{-1}\big),
 \label{eq:meso-H-leading-derivative}
\end{align}
where $\gamma_\beta=(b+b^{-1}-3)/4$. 

For $|x_j|\leq1$, we have $1\leq1+(c/s)^2x_j^2\leq s^{-2}$.
Since $bn-b+1=A_{n,b}/n$ by \eqref{eq:A-nb}, we get from \eqref{eq:I-nb} and \eqref{eq: Inb(L) and Hnb(L)} that $s^{2A_{n,b}}\leq H_{n,b}(c/s)\leq1$.
Thus $\log H_{n,b}(c/s)\to0$ as $s\uparrow1$ for each fixed $n$.
Fix $0<s<1$ with $ns\geq1$. 
Since $nu\geq ns\geq1$ for $s\leq u<1$, the error estimate in \eqref{eq:meso-H-leading-derivative} holds uniformly on $[s,1)$. 
Integrating \eqref{eq:meso-H-leading-derivative} from $1$ to $s$ with respect to $\dd u/u$, we obtain
\begin{align}
 \log H_{n,b}(c/s)
 &=\int_1^s\left(bn^2-\frac{(b-1)n}{1+u}+\gamma_\beta\right)
     \frac{\dd u}{u}
   +O_b\!\left(\frac1n\int_s^1\frac{\dd u}{u^2}\right)\notag\\
 &=bn^2\log s+(b-1)n\log\frac{1+s}{2s}+\gamma_\beta\log s
   +O_b\!\left(\frac{1-s}{ns}\right).
 \label{eq:meso-uniform-H}
\end{align}
Taking logarithms in \eqref{eq:exact-hard-factorization} and using
\eqref{eq:A-nb}, \eqref{eq:K-asymptotic} and \eqref{eq:meso-uniform-H}, we obtain
\begin{align}
 \log P_{n,\beta}(\alpha)
 &=A_{n,b}\log\frac cs+\log K_{n,b}+\log H_{n,b}(c/s)\notag\\
 &=bn^2\log c+(b-1)n\log\frac{1+s}{c}
   +\gamma_\beta\log(2ns)+\log\tau_\beta+O_\beta\big((ns)^{-1}\big).
 \label{eq:meso-uniform-log}
\end{align}
The errors in \eqref{eq:K-asymptotic} and \eqref{eq:meso-uniform-H} combine to give $O_\beta((ns)^{-1})$ since $n^{-1}+(1-s)/(ns)=1/(ns)$.

This completes the proof.
\end{proof}

\section{Proof of Theorem~\ref{thm: sine_beta}}
\label{sec:sine-large-gaps}

\begin{proof}
For each fixed $\lambda>0$, the bulk limit of the circular $\beta$-ensemble under the scaling $\theta\mapsto n\theta$ \cite[Theorem~6]{ValkoViragCircular2020} gives
\begin{equation}
 \lim_{n\to\infty}P_{n,\beta}\bigl(\lambda/(2n)\bigr)
 =p_\beta(\lambda).
 \label{eq:circular-to-sine-gap}
\end{equation}
Set $\alpha=\lambda/(2n)$. 
For $\max\{1,8M_\beta\}\leq\lambda\leq n$, with $M_\beta$ as in Theorem~\ref{thm:main}, we have $n\sin(\alpha/2)\geq\lambda/8\geq M_\beta$. 
Using the Taylor expansions
$$
 \log\cos x=-\frac{x^2}{2}+O(x^4),\qquad
 \log\frac{1+\sin x}{\cos x}=x+O(x^3),\qquad
 \log\frac{\sin x}{x}=O(x^2)
$$
with $x=\alpha/2$, we deduce from \eqref{eq:meso-uniform-log} and \eqref{eq:kappa-rho} that, uniformly in this range,
\begin{equation}
 \left|\log P_{n,\beta}\!\left(\frac{\lambda}{2n}\right)
 +\frac{\beta\lambda^2}{64}-\frac{\beta-2}{8}\lambda
 -\gamma_\beta\log\lambda-\log\kappa_\beta\right|
 \leq C_\beta\left(\frac1\lambda+\frac{\lambda^4}{n^2}\right).
 \label{eq:sine-finite-n-bound}
\end{equation}
Exponentiating the upper and lower bounds in \eqref{eq:sine-finite-n-bound}
and letting $n\to\infty$ at fixed $\lambda$, we obtain
\eqref{eq:sine-uniform-large-gap} from \eqref{eq:circular-to-sine-gap}.
\end{proof}

\section{Upper tail bound for the \texorpdfstring{$k$}{k}-th largest gap}
\label{sec:largest-gaps}

\subsection{Proof of Corollary~\ref{cor:largest-gap-upper}}

\begin{proof}
Fix $\beta>0$ and let
\begin{equation}
 N_n(x)=\#\{1\leq j\leq n:\tau_j^{(n)}>x\}.
 \label{eq:largest-count-definition}
\end{equation}
Since the gaps are ordered, Markov's inequality gives
\begin{equation}
 \Pp(\tau_k^{(n)}>x)=\Pp(N_n(x)\geq k)\leq\frac{\E N_n(x)}{k}.
 \label{eq:largest-raw-count-bound}
\end{equation}
To evaluate $\E N_n(x)$, write $nm_j^{(n)}=u_n(\tau_j^{(n)})$ as in \eqref{eq:largest-gap-rescaling}, where
\begin{equation}
 u_n(x)=8\sqrt{\frac{\log n}{\beta}}+\frac{4(\beta-2)}{\beta}
 +\frac4{\sqrt{\beta\log n}}
   \left(\frac{\gamma_\beta+1}{2}\log\log n+\delta_\beta+x\right).
 \label{eq:largest-threshold-definition}
\end{equation}
For $x$ in a fixed compact subset of $\R$, we have $0<u_n(x)<2\pi n$ for all sufficiently large $n$. 
All estimates below are uniform on this set.

For a fixed configuration, the set of starting points for which a counterclockwise arc of length $u_n(x)/n$ lies in the $j$-th largest gap has length
$$
 \left(m_j^{(n)}-\frac{u_n(x)}n\right)_+
 =\frac4{n\sqrt{\beta\log n}}(\tau_j^{(n)}-x)_+,
 \qquad a_+=\max\{a,0\}.
$$
Considering the rotation invariance, the expected total length of these sets is $2\pi P_{n,\beta}(u_n(x)/(2n))$. 
Hence
\begin{equation}
 \E\sum_{j=1}^n(\tau_j^{(n)}-x)_+
 =\frac{\pi n\sqrt{\beta\log n}}2
   P_{n,\beta}\!\left(\frac{u_n(x)}{2n}\right).
 \label{eq:largest-excess-identity}
\end{equation}

Writing $(a-x)_+=\int_x^\infty\mathbf1_{\{a>t\}}\dd t$ and using \eqref{eq:largest-count-definition}, we obtain
$$
 \E\sum_{j=1}^n(\tau_j^{(n)}-x)_+
 =\int_x^\infty\sum_{j=1}^n\Pp(\tau_j^{(n)}>t)\dd t
 =\int_x^\infty\E N_n(t)\dd t.
$$
By \eqref{eq:largest-excess-identity}, it follows that
\begin{align}
 \E N_n(x)
 &=-\frac{\pi n\sqrt{\beta\log n}}2
   \frac{\dd}{\dd x}P_{n,\beta}\!\left(\frac{u_n(x)}{2n}\right)\notag\\
 &=\frac{\pi n\sqrt{\beta\log n}}2
   P_{n,\beta}\!\left(\frac{u_n(x)}{2n}\right)
   \left(-\frac{\dd}{\dd x}\log P_{n,\beta}\!\left(\frac{u_n(x)}{2n}\right)\right).
 \label{eq:largest-count-derivative}
\end{align}

We first estimate the probability in \eqref{eq:largest-count-derivative}.
Since $u=u_n(x)\sim 8\sqrt{(\log n)/\beta}$, we may apply \eqref{eq:sine-finite-n-bound} with $\lambda=u$ for all sufficiently large $n$.
Following from \eqref{eq:largest-threshold-definition}, it shows that
\begin{align}
 -\frac{\beta u^2}{64}+\frac{\beta-2}{8}u
 &=-\frac\beta{64}\left(u-\frac{4(\beta-2)}{\beta}\right)^2
    +\frac{(\beta-2)^2}{4\beta}\notag\\
 &=-\log n-\frac{\gamma_\beta+1}{2}\log\log n-\delta_\beta-x
    +\frac{(\beta-2)^2}{4\beta}
    +O\!\left(\frac{(\log\log n)^2}{\log n}\right).
 \label{eq:largest-completed-square}
\end{align}
Since $\log u=\tfrac12\log\log n+\log(8/\sqrt\beta)+O((\log n)^{-1/2})$, we obtain from \eqref{eq:sine-finite-n-bound}, \eqref{eq:largest-completed-square} and the definition of $\delta_\beta$ in \eqref{eq:largest-gap-shift} that
\begin{equation}
 \frac{\pi n\sqrt{\beta\log n}}2
 P_{n,\beta}\!\left(\frac{u_n(x)}{2n}\right)
 =e^{-x}+O\bigl((\log n)^{-1/2}\bigr).
 \label{eq:largest-hole-threshold}
\end{equation}

To estimate the logarithmic derivative in \eqref{eq:largest-count-derivative},
set $s=\sin(u/(4n))$ and $c=\cos(u/(4n))$ for $u\asymp\sqrt{\log n}$.
We have $\dd s/\dd u=c/(4n)$ and $s\frac{\dd}{\dd s}\log(c/s)=-1/c^2$.
Taking the logarithmic derivative of \eqref{eq:exact-hard-factorization}
and using \eqref{eq:meso-H-leading-derivative} and \eqref{eq:A-nb}, we obtain
\begin{align}
 -\frac{\dd}{\dd u}\log P_{n,\beta}\!\left(\frac{u}{2n}\right)
 &=\frac{c}{4ns}\left(\frac{A_{n,b}}{c^2}-bn^2
    +\frac{(b-1)n}{1+s}-\gamma_\beta+O_\beta((ns)^{-1})\right)\notag\\
 &=\frac{bns-(b-1)}{4c}+O_\beta\!\left(\frac1{ns}\right)
 =\frac{\beta u}{32}+O_\beta(1).
 \label{eq:largest-log-derivative}
\end{align}
At $u=u_n(x)$, multiplying by $u_n'(x)=4/\sqrt{\beta\log n}$ yields
\begin{equation}
 -\frac{\dd}{\dd x}\log P_{n,\beta}\!\left(\frac{u_n(x)}{2n}\right)
 =1+O\bigl((\log n)^{-1/2}\bigr).
 \label{eq:largest-scaled-derivative}
\end{equation}
Multiplying \eqref{eq:largest-hole-threshold} by \eqref{eq:largest-scaled-derivative}
and using \eqref{eq:largest-count-derivative}, we obtain
\begin{equation}
 \E N_n(x)=e^{-x}+O\bigl((\log n)^{-1/2}\bigr).
 \label{eq:largest-count-mean}
\end{equation}
Combining \eqref{eq:largest-raw-count-bound} and \eqref{eq:largest-count-mean}
with the bound $\Pp(\tau_k^{(n)}>x)\leq1$ proves
\eqref{eq:largest-gap-upper} and \eqref{eq:largest-gap-upper-limit}.
\end{proof}

\subsection{A Poisson conjecture for the gap counts}
\label{sec:largest-gap-discussion}

The limiting mean in \eqref{eq:largest-count-mean} suggests the following conjecture.

\begin{conjecture}\label{conj:largest-gap-law}
For every fixed $\beta>0$ and $x\in\R$,
\begin{equation}
 N_n(x)\Rightarrow\operatorname{Poisson}(e^{-x})
 \qquad\text{as }n\to\infty.
 \label{eq:largest-poisson-conjecture}
\end{equation}
\end{conjecture}

Since $\{\tau_k^{(n)}\leq x\}=\{N_n(x)\leq k-1\}$, the conjecture would give
\begin{equation}
 \lim_{n\to\infty}\Pp(\tau_k^{(n)}\leq x)
 =\exp(-e^{-x})\sum_{j=0}^{k-1}\frac{e^{-jx}}{j!}
 \label{eq:largest-gap-law-conjecture}
\end{equation}
for each fixed $k\geq1$, in particular the standard Gumbel law for $k=1$.
For $\beta=2$, this agrees with \cite[Theorem~1]{FengWei}.
Their use of $\log(2\log n)$ accounts for the shift in their constant
\[
 c_1=\delta_2-\frac38\log2
 =\frac1{12}\log2+3\zeta'(-1)+\log\frac\pi2.
\]

Since \eqref{eq:largest-count-mean} gives the first moment, the method of
factorial moments reduces \eqref{eq:largest-poisson-conjecture} to proving
\begin{equation}
 \E[(N_n(x))_r]\longrightarrow e^{-rx},\qquad r\geq2,
 \label{eq:largest-factorial-target}
\end{equation}
where $(N)_r=N(N-1)\cdots(N-r+1)$.
Fix $r\geq2$ and $\boldsymbol x=(x_1,\ldots,x_r)\in\R^r$.
For all sufficiently large $n$ and $\boldsymbol y\in[0,2\pi)^r$,
let $Q_{n,r}(\boldsymbol y;\boldsymbol x)$ be the probability that the
$r$ counterclockwise arcs starting at $y_i$ with lengths $u_n(x_i)/n$
lie in distinct cyclic gaps. Integrating over the starting points as in
\eqref{eq:largest-excess-identity} gives
\begin{equation}
 \E\!\sum_{\substack{1\leq j_1,\ldots,j_r\leq n\\
                      j_1,\ldots,j_r\text{ distinct}}}
       \prod_{i=1}^r(\tau_{j_i}^{(n)}-x_i)_+
 =\left(\frac{n\sqrt{\beta\log n}}4\right)^r
 \int_{[0,2\pi)^r}Q_{n,r}(\boldsymbol y;\boldsymbol x)\dd\boldsymbol y.
 \label{eq:largest-multihole-integral}
\end{equation}
By \eqref{eq:largest-hole-threshold}, the right-hand side would converge
to $e^{-\sum_{i=1}^r x_i}$ if, for every fixed $\boldsymbol x$,
\begin{equation}
 \frac1{(2\pi)^r}\int_{[0,2\pi)^r}Q_{n,r}(\boldsymbol y;\boldsymbol x)\dd\boldsymbol y
 \sim\prod_{i=1}^r P_{n,\beta}\!\left(\frac{u_n(x_i)}{2n}\right).
 \label{eq:largest-averaged-target}
\end{equation}
To deduce \eqref{eq:largest-factorial-target} from
\eqref{eq:largest-averaged-target}, observe that for $h>0$,
\[
 \frac{(t-x)_+-(t-x-h)_+}{h}
 \leq\mathbf1_{\{t>x\}}\leq
 \frac{(t-x+h)_+-(t-x)_+}{h}.
\]
Multiply these bounds for $t=\tau_{j_i}^{(n)}$, $1\leq i\leq r$, sum over
ordered tuples of distinct indices and take expectations.
By \eqref{eq:largest-hole-threshold}, \eqref{eq:largest-multihole-integral}
and \eqref{eq:largest-averaged-target}, the resulting lower and upper bounds on $\E[(N_n(x))_r]$ would converge as $n\to\infty$ to
\[
 e^{-rx}\left(\frac{1-e^{-h}}h\right)^r
 \quad\text{and}\quad
 e^{-rx}\left(\frac{e^h-1}h\right)^r,
\]
respectively. Letting $h\downarrow0$ would then give \eqref{eq:largest-factorial-target},
as in \cite[Lemma~1]{FengWei} and \cite[Section~4]{CharlierLargest}.

To prove \eqref{eq:largest-averaged-target}, one could first establish
factorization of the joint empty-arc probability with relative error
$o(1)$, uniformly when the pairwise circular distances between starting
points exceed a fixed $\delta\in(0,\pi)$. In this region the probability
that two arcs lie in the same gap is at most $rP_{n,\beta}(\delta/2)$,
since a counterclockwise arc of length $\delta$ from one of the starting
points must then be empty. This bound is exponentially small in $n^2$
by Theorem~\ref{thm:main}. For the remaining configurations one would
need to show that their contribution to the right-hand side of
\eqref{eq:largest-multihole-integral} vanishes as $n\to\infty$ and then
$\delta\downarrow0$.

For a single arc, \eqref{eq:sine-finite-n-bound} and
\eqref{eq:sine-uniform-large-gap} give
\begin{equation}
 P_{n,\beta}\!\left(\frac{u_n(x)}{2n}\right)
 =p_\beta(u_n(x))\left(1+O\bigl((\log n)^{-1/2}\bigr)\right)
 \label{eq:largest-sine-comparison}
\end{equation}
locally uniformly in $x$. A comparison for several separated arcs
with uniform relative error $o(1)$ would reduce the factorization
problem to the corresponding one for the Sine$_\beta$ process.

\appendix
\section{A hard-edge derivation of the macroscopic asymptotics}\label{app:hard-edge}
For fixed $\alpha\in(0,\pi)$ and $\beta>0$, we recover the expansion in
Theorem~\ref{thm:main} through its constant term, with an $o(1)$ remainder in the exponent.

\subsection{The relative hard-edge free energy}\label{sec:relative-free-energy}
The required relative partition function is covered by the hard-edge part of the Borot-Guionnet one-cut expansion \cite{BorotGuionnet}.
We include the verification of their hypotheses and the evaluation of all coefficients needed here.

\begin{proposition}[Relative hard-edge asymptotics]
\label{prop:hard-relative}
For fixed $b>0$ and fixed $L>0$, set
\begin{equation}
 r_L=\sqrt{1+L^2},\qquad \ell_L=\log(1+L^2).
 \label{eq:r-ell}
\end{equation}
Then
\begin{equation}
 \log H_{n,b}(L)
 =-\frac b2n^2\ell_L
 +(b-1)n\log\frac{1+r_L}{2}
 -\frac{\gamma_\beta}{2}\ell_L+o(1).
 \label{eq:hard-relative-asymptotic}
\end{equation}
\end{proposition}

\begin{proof}
We proceed with the proof according to the following steps.

\medskip
\noindent\emph{The equilibrium measure and the hard-edge hypotheses.}
For a potential $W$ on $[-1,1]$, define
\begin{equation}
 \mathfrak Z_{n,b}[W]
 =\int_{[-1,1]^n}|\Delta(x)|^{2b}
 \exp\left(-bn\sum_{j=1}^nW(x_j)\right)\prod_{j=1}^n\dd x_j.
 \label{eq:Z-frak}
\end{equation}
With
\begin{equation}
 V_L(x)=\log(1+L^2x^2),\qquad
 t_n=1+\frac{b^{-1}-1}{n},
 \label{eq:VL-tn}
\end{equation}
the integral in \eqref{eq:I-nb} becomes
\begin{equation}
 I_{n,b}(L)=\mathfrak Z_{n,b}[t_nV_L],\qquad
 I_{n,b}(0)=\mathfrak Z_{n,b}[0].
 \label{eq:I-as-Z}
\end{equation}

For $0\leq t\leq1$, the equilibrium measure for the potential $tV_L$ is
\begin{equation}
 \dd\mu_{t,L}(x)
 =\frac{1-t+t\,r_L/(1+L^2x^2)}{\pi\sqrt{1-x^2}}\,\dd x.
 \label{eq:mutL}
\end{equation}
To verify this, recall that the equilibrium measure minimizes
\[
 \mathcal E_{t,L}[\mu]
 =t\int_{-1}^1V_L(x)\,\dd\mu(x)
 -\iint_{[-1,1]^2}\log|x-y|\,\dd\mu(x)\dd\mu(y).
\]
By the Euler--Lagrange characterization, it suffices to check that the
candidate density in \eqref{eq:mutL} defines a probability measure and
satisfies
\[
 2\int_{-1}^1\log|x-y|\,\dd\mu_{t,L}(y)-tV_L(x)
 =\ell^{\mathrm{eq}}_{t,L},\qquad x\in[-1,1],
\]
throughout $[-1,1]$, for some constant $\ell^{\mathrm{eq}}_{t,L}$ depending on $t$ and $L$ but independent of $x$.
Indeed, differentiating with respect to $x$ in the interior of the support $[-1,1]$ yields that
\begin{equation}
 \operatorname{PV}\int_{-1}^1\frac{\dd\mu_{t,L}(y)}{x-y}
 =\frac t2V_L'(x)=\frac{tL^2x}{1+L^2x^2},\qquad -1<x<1.
 \label{eq:mutL-EL}
\end{equation}
Let $\nu_I$ be the arcsine probability measure on $I=[-1,1]$, that is, 
\begin{equation}
 \dd\nu_I(x)=\frac{\dd x}{\pi\sqrt{1-x^2}}.
 \label{eq:arcsine-measure}
\end{equation}
Its Stieltjes transform is
\begin{equation*}
  \int_{-1}^{1}\frac{\dd \nu_I(y)}{z-y}=\frac{1}{\sqrt{z^2-1}},
\end{equation*}
with the branch satisfying $\sqrt{z^2-1}\sim z$ at infinity.  
Taking boundary values on $(-1,1)$ gives
\begin{equation}
 \operatorname{PV}\int_{-1}^1\frac{\dd\nu_I(y)}{x-y}=0,
 \qquad -1<x<1.
 \label{eq:arcsine-PV}
\end{equation}
Set
\begin{equation}
  \dd\nu_L(x):=\frac{r_L}{1+L^2x^2}\dd\nu_I(x).
  \label{eq:nuL-definition}
\end{equation}
This measure has total mass one, because
\begin{equation}
 \int_{-1}^1\frac{\dd\nu_I(x)}{1+L^2x^2}
 \overset{x=\cos\theta}{=}\frac1\pi\int_0^\pi\frac{\dd\theta}{1+L^2\cos^2\theta}
 =\frac1{r_L}.
 \label{eq:nuL-normalization}
\end{equation}
For $L=c/s$, weighting the arcsine measure \eqref{eq:arcsine-measure} by $s/q_s$ gives the probability measure
\begin{equation}
 \dd\nu_{c/s}(y)=\frac{s\dd y}{\pi q_s(y)\sqrt{1-y^2}},\qquad -1<y<1.
 \label{eq:hard-hard-equilibrium}
\end{equation}
A straight calculation yields
$$
 \operatorname{PV}\int_{-1}^1\frac{\dd\nu_L(y)}{x-y}
 =\frac{r_L}{1+L^2x^2}
 \left(L^2x\int_{-1}^1\frac{\dd\nu_I(y)}{1+L^2y^2}\right)
 =\frac{L^2x}{1+L^2x^2}=\frac{1}{2}V_{L}'(x),
$$
where we have used the identity
$$
 \frac1{(1+L^2y^2)(x-y)}
 =\frac1{1+L^2x^2}
 \left(\frac1{x-y}+\frac{L^2y+L^2x}{1+L^2y^2}\right),
$$
and also noted \eqref{eq:arcsine-PV} and that $L^2y/(1+L^2y^2)$ is odd on $(-1,1)$.
Thus $\mu_{t,L}:=(1-t)\nu_I+t\nu_L$ is a probability measure with a strictly positive density on $(-1,1)$, so its support is $[-1,1]$.  
It satisfies \eqref{eq:mutL-EL}, and its logarithmic potential is continuous on $[-1,1]$, so integration of that equation gives the Euler--Lagrange condition on the whole support.  
The variational characterization and uniqueness of the minimizer prove \eqref{eq:mutL}.

Both endpoints of the support $[-1,1]$ are hard.  
The off-criticality function in \cite[Section~4]{BorotGuionnet} is
\begin{equation}
 S_{t,L}(x)=1-t+\frac{tr_L}{1+L^2x^2}\geq\frac1{r_L},
 \qquad 0\leq t\leq1,\quad -1\leq x\leq1.
 \label{eq:offcriticality}
\end{equation}
For fixed $L$, it remains bounded away from zero for $t$ in a neighborhood of $[0,1]$.  
The potential $V_L$ is holomorphic in a neighborhood of $[-1,1]$ avoiding $\pm\mathrm i/L$.  
Both neighborhoods and the lower bound for $S_{t,L}$ may depend on $L$, which is fixed throughout the proof.  
Moreover, the $n$-dependent potential $t_nV_L$ has the exact expansion
\begin{equation*}
 t_nV_L=\sum_{k\geq0}n^{-k}V^{\{k\}},
\end{equation*}
where 
\begin{equation}
 V^{\{0\}}=V_L,\qquad V^{\{1\}}=(b^{-1}-1)V_L,
 \qquad V^{\{k\}}=0\quad(k\geq2).
 \label{eq:Vn-expansion}
\end{equation}
Hypotheses~4.1--4.5 of \cite{BorotGuionnet} therefore hold along the interpolation.  
Their Theorem~4.1 gives the correlator expansion, and Section~5.1 explicitly explains that the hard-hard case yields their Proposition~1.1.
Lemma~5.1 and Corollary~5.1 then give an expansion through $o(1)$ for the relative free-energy.

\medskip
\noindent\emph{From correlators to the relative free energy.}
Let $\mathbb E_t$ denote expectation with respect to the probability measure
\begin{equation}\label{eq: a defined prob measure}
 \frac1{\mathfrak Z_{n,b}[tV_L]}|\Delta(x)|^{2b}
 \exp\left(-bnt\sum_{j=1}^nV_L(x_j)\right)\prod_{j=1}^n\dd x_j.
\end{equation}
The one-point correlator is the expected Stieltjes transform of the
unnormalized empirical measure $M_n=\sum_{j=1}^n\delta_{x_j}$:
\begin{equation}\label{eq:def of W_{1,t}}
 W_{1,t}(z)=\mathbb E_t\int_{-1}^1\frac{\dd M_n(x)}{z-x}
 =\mathbb E_t\sum_{j=1}^n\frac1{z-x_j},
 \qquad z\in\mathbb C\setminus[-1,1].
\end{equation}
More generally, the higher correlators are the joint cumulants of these transforms; in particular, the two-point correlator is their covariance.  
Proposition~1.1 and equation~(1-5) of \cite{BorotGuionnet} give
\begin{equation}
 W_{1,t}(z)=nw_{-1,t}(z)+w_{0,t}(z)+n^{-1}w_{1,t}(z)+o(n^{-1}).
 \label{eq:W1-structure}
\end{equation}
The leading coefficient is the Stieltjes transform of the equilibrium measure:
\[
 w_{-1,t}(z)=\int_{-1}^1\frac{\dd\mu_{t,L}(x)}{z-x}.
\]
In the notation of \cite{BorotGuionnet}, the coefficients are
\begin{align}
 w_{-1,t}&=\mathcal W_{1,t}^{(0;0)},\nonumber\\
 w_{0,t}&=(1-b^{-1})\mathcal W_{1,t}^{(0;1)},\nonumber\\
 w_{1,t}&=(1-b^{-1})^2\mathcal W_{1,t}^{(0;2)}
              +b^{-1}\mathcal W_{1,t}^{(1;0)}.
 \label{eq:W1-b-structure}
\end{align}
To match the convention of \cite{BorotGuionnet}, their Vandermonde exponent denoted by $\beta$ is our $2b$ here, while their $N$ is our $n$.
Thus their potential factor $N\beta/2$ is $nb$. Thus the two combinations in their equation~(1-5) become $\beta/2=b$ and $1-2/\beta=1-b^{-1}$, exactly as in \eqref{eq:W1-b-structure}.
The four functions $\mathcal W_{1,t}^{(g;k)}$ displayed here depend on $t,L$ and the spectral variable, but not on $b$.  
Indeed, in their notation \cite[Proposition~1.1]{BorotGuionnet}, the $m$-point correlator has an expansion beginning with the power $n^{2-m}$.
Taking $m=1$ there therefore gives successively the powers $n$, $1$, and $n^{-1}$ as given in \eqref{eq:W1-structure}.
Their equation~(1--5) further separates the dependence of these coefficients on the parameter $\beta=2b$ and precisely gives \eqref{eq:W1-b-structure}.

With the aid of \eqref{eq:W1-b-structure}, we can rewrite \eqref{eq:W1-structure} as
\begin{align}
 W_{1,t}=n\mathcal W_{1,t}^{(0;0)}
 +(1-b^{-1})\mathcal W_{1,t}^{(0;1)}
 +n^{-1}\left((1-b^{-1})^2\mathcal W_{1,t}^{(0;2)}
 +b^{-1}\mathcal W_{1,t}^{(1;0)}\right)+o(n^{-1}).
 \label{eq:W1-expanded-detail}
\end{align}
Choose a positively oriented contour $\mathcal C_L$ surrounding $[-1,1]$ such that the contour and its interior lie in a domain where $V_L$ is holomorphic, and define
\[
 \mathcal I_L[f]
 =\oint_{\mathcal C_L}V_L(z)f(z)\frac{\dd z}{2\pi\mathrm i}.
\]
The contour excludes $\pm\mathrm i/L$ and has positive distance from $[-1,1]$. 
For each configuration $(x_1,\ldots,x_n)$, it follows from Cauchy's formula that
\begin{equation*}
  \sum_{j=1}^{n}V_{L}(x_j)=\oint_{\mathcal C_L}V_{L}(z)\left(\sum_{j=1}^{n}\frac{1}{z-x_j}\right)\frac{\dd z}{2\pi\mathrm i}.
\end{equation*}
Since the integrand is uniformly bounded on $\mathcal C_L$ for all particle configurations, we may therefore interchange the expectation and the contour integral to obtain
\[
 \mathbb E_t\sum_{j=1}^nV_L(x_j)=\mathcal I_L[W_{1,t}],
\]
where we additionally used \eqref{eq:def of W_{1,t}}.
To obtain $\log H_{n,b}(L)$ from the correlator expansion, set
\[
 \mathcal L_{n,b}(t)
 =\log\frac{\mathfrak Z_{n,b}[tV_L]}{\mathfrak Z_{n,b}[0]}.
\]
By \eqref{eq: Inb(L) and Hnb(L)} and \eqref{eq:I-as-Z}, $\mathcal L_{n,b}(t_n)=\log H_{n,b}(L)$, while $\mathcal L_{n,b}(0)=0$.  
Thus it suffices to compute $\partial_t\mathcal L_{n,b}(t)$ and integrate from $0$ to $t_n$.
For fixed $n,b,L$, the integrand defining $\mathfrak Z_{n,b}[tV_L]$
and its $t$-derivative are bounded on $[-1,1]^n$, uniformly for $t$ in
compact intervals, since $V_L$ is bounded on $[-1,1]$.
We may therefore differentiate under the integral.
Since $\mathfrak Z_{n,b}[0]$ is independent of $t$, we obtain
\begin{align}
 \partial_t\mathcal L_{n,b}(t)
 =\frac{\partial_t\mathfrak Z_{n,b}[tV_L]}{\mathfrak Z_{n,b}[tV_L]}
 \overset{\eqref{eq: a defined prob measure}}{=}-bn\,\mathbb E_t\left[\sum_{j=1}^nV_L(x_j)\right]
 =-bn\,\mathcal I_L[W_{1,t}].
 \label{eq:free-energy-derivative}
\end{align}
Substituting the expansion \eqref{eq:W1-expanded-detail} for $W_{1,t}$ into \eqref{eq:free-energy-derivative}, we obtain
\begin{align*}
 \partial_t\mathcal L_{n,b}(t)
 =-bn^2\mathcal I_L[\mathcal W_{1,t}^{(0;0)}]-(b-1)n\mathcal I_L[\mathcal W_{1,t}^{(0;1)}]
 -\mathcal I_L[\mathcal W_{1,t}^{(1;0)}]
 -(b+b^{-1}-2)\mathcal I_L[\mathcal W_{1,t}^{(0;2)}]+o(1).
\end{align*}
Define the $b$-independent coefficient functions
\begin{align*}
 &\mathsf E_L(t)=-\int_0^t\mathcal I_L[\mathcal W_{1,u}^{(0;0)}]\,\dd u,
 &&\mathsf F_L(t)=-\int_0^t\mathcal I_L[\mathcal W_{1,u}^{(0;1)}]\,\dd u,\\
 &\mathsf G_L(t)=-\int_0^t\mathcal I_L[\mathcal W_{1,u}^{(1;0)}]\,\dd u,
 &&\mathsf J_L(t)=-\int_0^t\mathcal I_L[\mathcal W_{1,u}^{(0;2)}]\,\dd u.
\end{align*}
Since $\mathcal L_{n,b}(0)=0$, integration from $0$ to $t$ therefore gives
\begin{align}
 \mathcal L_{n,b}(t)
 =bn^2\mathsf E_L(t)+(b-1)n\mathsf F_L(t)+\mathsf G_L(t)
 +(b+b^{-1}-2)\mathsf J_L(t)+o(1),
 \label{eq:Lnb-structure}
\end{align}
uniformly for $t$ near $[0,1]$.  The two order-one coefficients have
different dependence on $b$ and must be kept separate.

\medskip
\noindent\emph{The $n$-dependent potential.}
Put $\varepsilon_b=b^{-1}-1$, so that $t_n=1+\varepsilon_b/n$ and
$\log H_{n,b}(L)=\mathcal L_{n,b}(t_n)$ by \eqref{eq:I-as-Z}.
For fixed $L$, choose a compact real interval containing $[0,1]$ in its
interior on which $S_{t,L}(x)$ is bounded away from zero uniformly in
$t$ and $x\in[-1,1]$.
The expansion of $W_{1,t}$ is uniform in $t$ on this interval and in the
spectral variable on the fixed contour $\mathcal C_L$, by
\cite[Theorem~4.1 and the proof of Corollary~5.1]{BorotGuionnet}.
Integrating \eqref{eq:free-energy-derivative} therefore gives a uniform
remainder in \eqref{eq:Lnb-structure}, so we may substitute $t=t_n$.

We also need regularity of the coefficient functions in $t$.
Since $S_{t,L}(z)$ is jointly holomorphic in $t$ and $z$ away from
$z=\pm\mathrm i/L$, this lower bound ensures that it remains nonzero
when $t$ and $z$ vary in sufficiently small complex neighborhoods of
the parameter interval and $[-1,1]$, respectively.
The endpoints remain fixed, and \eqref{eq:mutL} gives
$\mu_{t,L}=(1-t)\nu_I+t\nu_L$, which is analytic in $t$.
The inverse loop operator and the recursive formulas in
\cite[equations~(4-5) and~(4-18)]{BorotGuionnet} thus give correlator
coefficients holomorphic in $t$ on fixed contours in these neighborhoods.
Contour integration and taking primitives preserve this analyticity.
In particular, near $t=1$, we have
\[
 \mathsf E_L\in C^2,\qquad \mathsf F_L\in C^1,\qquad
 \mathsf G_L,\mathsf J_L\in C^0.
\]
These regularity properties justify Taylor's formula at $t_n$.
The order-$n^2$ coefficient must be expanded through the quadratic term,
the order-$n$ coefficient through the linear term, and the order-one
coefficients only at $t=1$:
\begin{align*}
 \mathsf E_L(t_n)
 &=\mathsf E_L(1)+\frac{\varepsilon_b}{n}\mathsf E_L'(1)
       +\frac{\varepsilon_b^2}{2n^2}\mathsf E_L''(1)+o(n^{-2}),\\
 \mathsf F_L(t_n)
 &=\mathsf F_L(1)+\frac{\varepsilon_b}{n}\mathsf F_L'(1)+o(n^{-1}),\\
 \mathsf G_L(t_n)&=\mathsf G_L(1)+o(1),\quad {\rm and} \quad
 \mathsf J_L(t_n)=\mathsf J_L(1)+o(1).
\end{align*}
Consequently,
\begin{multline}
 \log H_{n,b}(L)
 =bn^2\mathsf E_L(1)
 +(b-1)n\bigl(\mathsf F_L(1)-\mathsf E_L'(1)\bigr)
 \\
 +\mathsf G_L(1)+(b+b^{-1}-2)
 \left(\mathsf J_L(1)+\frac12\mathsf E_L''(1)-\mathsf F_L'(1)\right)
 +o(1).
 \label{eq:H-structural}
\end{multline}

\medskip
\noindent\emph{Calibration from the classical circular ensembles.}
It remains to determine the four $b$-independent coefficients in \eqref{eq:H-structural}.
We use the fixed-arc formulas for $\beta=2,4$ in \cite[Corollary~2.6 and Remark~2.7]{CGMY}; the $\beta=2$ formula also follows from \cite{Krasovsky2004}.

We use $n$ and $\alpha$ for the particle number $N$ and gap parameter
$t_0$ in \cite[Section~2.3]{CGMY}, and write their thinning parameter
$s$ as $\sigma$.  Their symbol is then
\[
 g_{\alpha,\sigma}(e^{\mathrm i\theta})
 =\begin{cases}
 \sigma,&|\theta|\leq\alpha,\\
 1,&\alpha<|\theta|\leq\pi,
 \end{cases}
\]
and their circular average is
\[
 \mathrm E_n^{[\beta]}(\alpha;\sigma)
 =\mathbb E_{\mathrm C\beta\mathrm E_n}
       \prod_{j=1}^ng_{\alpha,\sigma}(e^{\mathrm i\phi_j})
 =\mathbb E_{\mathrm C\beta\mathrm E_n}\sigma^{\mathcal N_{\alpha}},
\]
where $\mathcal N_{\alpha}$ counts the eigenangles in $[-\alpha,\alpha]$.
At $\sigma=0$ this generating function is the probability that
$[-\alpha,\alpha]$ is empty, so
\begin{equation}
 P_{n,\beta}(\alpha)=\mathrm E_n^{[\beta]}(\alpha;0).
 \label{eq:CGMY-gap-identification}
\end{equation}
For $b=1,2$, corresponding to $\beta=2,4$, one obtains from \cite[Corollary~2.6 and Remark~2.7]{CGMY} that
\begin{align}
 P_{n,2}(\alpha)
 &=\left(2^{1/12}e^{3\zeta'(-1)}+o(1)\right)
       c^{n^2}(ns)^{-1/4},
 \label{eq:CGMY-beta2-gap}\\
 P_{n,4}(\alpha)
 &=\left(2^{-4/3}e^{\frac32\zeta'(-1)}+o(1)\right)
       \left(\frac{1+s}{c}\right)^n c^{2n^2}(ns)^{-1/8},
 \label{eq:CGMY-beta4-gap}
\end{align}
with $s$ and $c$ defined in \eqref{eq:notation}.
The exact factorization \eqref{eq:exact-hard-factorization} converts them to the relative hard-edge factor by
\begin{equation}
 \log H_{n,b}(L)
 =\log P_{n,2b}(\alpha)-A_{n,b}\log L-\log K_{n,b}.
 \label{eq:H-from-circular-gap}
\end{equation}
The independent gamma-product Lemma~\ref{lem:gamma-product} gives
\begin{align*}
 \log K_{n,1}
 &=-\frac14\log n+\frac1{12}\log2+3\zeta'(-1)+o(1),\\
 \log K_{n,2}
 &=n\log2-\frac18\log n-\frac43\log2+\frac32\zeta'(-1)+o(1).
\end{align*}
Using $L=c/s$, $A_{n,1}=n^2$, and $A_{n,2}=2n^2-n$ in
\eqref{eq:H-from-circular-gap}, the $\log n$ terms and the constants cancel.  
The remaining expressions are
\begin{align*}
 \log H_{n,1}(L)
 &=n^2\log s-\frac14\log s+o(1),\\
 \log H_{n,2}(L)
 &=2n^2\log s+n\log\frac{1+s}{2s}-\frac18\log s+o(1).
\end{align*}
Noting also $r_L=1/s$ and $\ell_L=-2\log s$, we obtain
\begin{align}
 \log H_{n,1}(L)
 &=-\frac12n^2\ell_L+\frac18\ell_L+o(1),
 \label{eq:H-b1}\\
 \log H_{n,2}(L)
 &=-n^2\ell_L+n\log\frac{1+r_L}{2}+\frac1{16}\ell_L+o(1).
 \label{eq:H-b2}
\end{align}
Comparison with \eqref{eq:H-structural}, first at $b=1$ and then at
$b=2$, determines the four coefficients:
\begin{align}
 &\mathsf E_L(1)=-\frac12\ell_L, &&\mathsf G_L(1)=\frac18\ell_L,\nonumber\\
 &\mathsf F_L(1)-\mathsf E_L'(1)=\log\frac{1+r_L}{2}, &&\mathsf J_L(1)+\frac12\mathsf E_L''(1)-\mathsf F_L'(1)=-\frac18\ell_L.
 \label{eq:four-calibrations}
\end{align}
Substituting these values into \eqref{eq:H-structural} proves
\eqref{eq:hard-relative-asymptotic}.
\end{proof}

\begin{remark}
The calibration in \eqref{eq:H-b1}--\eqref{eq:H-b2} uses only rigorous finite-$n$ circular-ensemble asymptotics.
Alternatively, the same four quantities can be obtained by explicitly solving the Borot--Guionnet loop equations for $W_1$ through order $n^{-1}$.
The structural argument above avoids that model-specific residue calculation.
\end{remark}

\subsection{The macroscopic asymptotics}
We substitute \eqref{eq:K-asymptotic} and \eqref{eq:hard-relative-asymptotic}
into the exact factorization \eqref{eq:exact-hard-factorization}. Since
\begin{equation}
 L=\frac cs,
 \qquad r_L=\frac1s,
 \qquad \ell_L=-2\log s,
 \label{eq:L-r-s}
\end{equation}
the $n^2$ terms combine to $bn^2\log c$, the $n$ terms combine to
\begin{equation*}
 (b-1)n\log\frac{1+s}{c}=(b-1)n\log\left(\sec\frac{\alpha}{2}+\tan\frac{\alpha}{2}\right),
\end{equation*}
and the logarithmic and constant terms combine to
\begin{equation*}
 \gamma_\beta\log(ns)+\log\mathsf C_b=\gamma_\beta\log(2ns)+\log\tau_\beta.
\end{equation*}
Thus, for fixed $\alpha\in(0,\pi)$ and $\beta>0$, as $n\to\infty$,
\begin{equation}
 P_{n,\beta}(\alpha)
 =\tau_\beta(2ns)^{\gamma_\beta} c^{bn^2}
   \left(\frac{1+s}{c}\right)^{(b-1)n}\bigl(1+o(1)\bigr).
 \label{eq:main-asymptotic}
\end{equation}

\begin{remark}[Equilibrium averages]\label{rem:equilibrium-averages}
The centering term for $P_2$ in \eqref{eq:um-notation} and the leading term
of $\E_s V$ in \eqref{eq:ward-equilibrium-sums} can both be computed
from the equilibrium measure $\nu_{c/s}$.
Indeed, by \eqref{eq:arcsine-measure} and \eqref{eq:hard-hard-equilibrium},
$q_s(x)\dd\nu_{c/s}(x)=s\dd\nu_I(x)$.
Using $q_s(x)=s^2+c^2x^2$ and $v(x)=q_s(x)(1-x^2)$, we obtain for $0<s<1$
\begin{align}
 &n\int_{-1}^1 x^2\dd\nu_{c/s}(x)
 =\frac{n}{c^2}\int_{-1}^1\bigl(q_s(x)-s^2\bigr)\dd\nu_{c/s}(x)
 =\frac{n(s-s^2)}{c^2}=\frac{ns}{1+s},\label{eq:equilibrium-P2}\\
 &n\int_{-1}^1 v(x)\dd\nu_{c/s}(x)
 =ns\int_{-1}^1(1-x^2)\dd\nu_I(x)=\frac{ns}{2}.\label{eq:equilibrium-V}
\end{align}
\end{remark}

\section{An independent geometric derivation on a Jordan arc}\label{sec:geometric derivation}
We use the Jordan-arc formula in \cite{CJV} to derive the macroscopic asymptotics in Theorem~\ref{thm:main} up to the constant term.
For a rectifiable Jordan arc $\Gamma$, let
\begin{equation}
 Z_{n,b}(\Gamma)
 :=\frac1{n!}\int_{\Gamma^n}
 \prod_{1\le j<k\le n}|z_j-z_k|^{2b}
 \prod_{j=1}^n|\dd z_j|.
 \label{eq:arc-partition}
\end{equation}
Fix $b=\beta/2>0$ and $\alpha\in(0,\pi)$. We compare the partition functions on
\begin{equation}
 C_\alpha=\{e^{\mathrm i\theta}:\alpha\leq\theta\leq2\pi-\alpha\}
 \qquad\text{and}\qquad I=[-1,1].
 \label{eq:C-alpha}
\end{equation}
By \eqref{eq:gap-probability-integral} and \eqref{eq:gap-hard-hard-exact},
$n!Z_{n,b}(C_\alpha)=(2L)^{A_{n,b}}I_{n,b}(L)$.
Since $n!Z_{n,b}(I)=I_{n,b}(0)$ by \eqref{eq:I-nb}, the definition
of $H_{n,b}$ in \eqref{eq: Inb(L) and Hnb(L)} gives
\begin{equation}
 \frac{Z_{n,b}(C_\alpha)}{Z_{n,b}(I)}
 =(2L)^{A_{n,b}}H_{n,b}(L).
 \label{eq:arc-hardedge-exact}
\end{equation}

\subsection{The Jordan-arc formula}\label{sec:arc}
Let $\Gamma$ be a fixed analytic Jordan arc with endpoints $-1$ and $1$.
Its equilibrium parametrization $z_e:I\to\Gamma$ fixes both endpoints and maps the arcsine measure $\dd t/(\pi\sqrt{1-t^2})$ to the equilibrium measure of $\Gamma$. 
Write $\tau_e=z_e^{-1}$ and set
\begin{equation}
 d_0(\Gamma)=-\frac2\pi\int_0^\pi\log|z_e'(\cos\theta)|\dd\theta.
 \label{eq:log-jacobian-mean}
\end{equation}
The normalization in \cite[Eq.~(6)]{CJV} divides $Z_{n,b}(\Gamma)$ by $(2\capa(\Gamma))^{bn^2}e^{(b-1)n d_0(\Gamma)/2}$.
This factor equals one for $I$ since $2\capa(I)=1$ and $d_0(I)=0$.
Thus \cite[Theorem~1.2]{CJV} gives, as $n\to\infty$,
\begin{equation}
 \log\frac{Z_{n,b}(\Gamma)}{Z_{n,b}(I)}
 =bn^2\log(2\capa(\Gamma))+\frac{b-1}{2}n d_0(\Gamma)
 +\frac{J^A(\Gamma)}{24}+\frac{(b-1)^2}{8b}J^F(\Gamma)+o(1).
 \label{eq:corrected-arc}
\end{equation}
The arc energy $J^A$ is explicit for circular arcs \cite[Section~1.3]{CJV}.
To evaluate the Fekete energy $J^F$, we use \cite[Eq.~(13)]{CJV}.
Let $h$ map the exterior of the curve obtained by opening $\Gamma$ with $z\mapsto z+\sqrt{z^2-1}$ conformally onto the exterior of the unit disk, with $h(\infty)=\infty$ and $h'(\infty)>0$. 
The square root is analytic off $\Gamma$ and asymptotic to $z$ at infinity. 
For $z\in\Gamma$, we put
\begin{equation}
 m_\Gamma(z)=-\frac12\log\left|\frac{1-z^2}{1-\tau_e(z)^2}\right|,
 \qquad u(z)=\log|\tau_e'(z)|-m_\Gamma(z),
 \label{eq:m-definition}
\end{equation}
with endpoint values given by continuity. Then
\begin{equation}
 J^F(\Gamma)=\mathcal D_{\C\setminus\Gamma}(u)
 +3\log|h'(-1)h'(1)|-2\bigl(d_0(\Gamma)+\log(2\capa(\Gamma))\bigr),
 \label{eq:JF-definition}
\end{equation}
where $\mathcal D_{\C\setminus\Gamma}(u)=\pi^{-1}\int_{\C\setminus\Gamma}|\nabla u|^2\dd A$
and $u$ is extended harmonically to a bounded function on $\C\setminus\Gamma$.

\subsection{Geometry of a circular arc}\label{sec:circular-geometry}
The affine map $v_\alpha(z)=\cos\alpha+\mathrm i z\sin\alpha$ takes $\Gamma_\alpha:=v_\alpha^{-1}(C_\alpha)$ onto $C_\alpha$ and sends $\pm1$ to $e^{\pm\mathrm i\alpha}$. 
By \cite[Section~1.3]{CJV}, $\capa(C_\alpha)=c$, $h(w)=sw-\mathrm ic$, and
\begin{equation}
 2\capa(\Gamma_\alpha)=\frac{2c}{\sin\alpha}=\frac1s,\qquad
 J^A(\Gamma_\alpha)=-6\log s,\qquad
 z_e(t)=v_\alpha^{-1}\big(e^{2\mathrm i\arccos(ct)}\big).
 \label{eq:ze-circular}
\end{equation}
Differentiating \eqref{eq:ze-circular} gives $|z_e'(t)|=1/(s\sqrt{1-c^2t^2})$. 
Since $|v_\alpha(z_e(t))|=1$, we have
$$
 |1-z_e(t)^2|
 =\frac{|v_\alpha(z_e(t))^2-2\cos\alpha\,v_\alpha(z_e(t))+1|}{\sin^2\alpha}
 =\frac{2|2c^2t^2-1-\cos\alpha|}{\sin^2\alpha}=\frac{1-t^2}{s^2}.
$$
Thus \eqref{eq:m-definition} gives $m_{\Gamma_\alpha}=\log s$ and $u(z_e(t))=\tfrac12\log(1-c^2t^2)$.

Set $t=\cos\theta$ and $r=(1-s)/(1+s)\in(0,1)$.
The factorization $1-c^2\cos^2\theta=\tfrac14(1+s)^2|1-re^{2\mathrm i\theta}|^2$
yields the Fourier expansion
\begin{equation}
 u(z_e(\cos\theta))=\log\frac{1+s}{2}
 -\sum_{k=1}^\infty\frac{r^k}{k}\cos(2k\theta).
 \label{eq:u-Fourier}
\end{equation}
Since $-\log|z_e'|=\log s+u\circ z_e$, averaging \eqref{eq:u-Fourier} in
\eqref{eq:log-jacobian-mean} yields
\begin{equation}
 d_0(\Gamma_\alpha)=2\log\frac{s(1+s)}2.
 \label{eq:cap-d0}
\end{equation}
Let $u_j$ be the coefficient of $\cos(j\theta)$ in \eqref{eq:u-Fourier}
and $\mathbf u=(\sqrt j\,u_j)_{j\geq1}$. By \cite[Section~1.3]{CJV}, every even column of the arc--Grunsky operator $B$ of $\Gamma_\alpha$ vanishes.
As $u_{2k-1}=0$ for every $k\geq1$, we have $B\mathbf u=0$. Hence \cite[Proposition~3.6]{CJV} gives
\begin{equation}
 \mathcal D_{\C\setminus\Gamma_\alpha}(u)
 =\mathbf u^{\mathsf T}(\operatorname{Id}+B)^{-1}\mathbf u
 =2\sum_{k=1}^\infty\frac{r^{2k}}k
 =-2\log(1-r^2)=2\log\frac{(1+s)^2}{4s}.
 \label{eq:Fekete-Dirichlet}
\end{equation}
Substituting \eqref{eq:ze-circular}, \eqref{eq:cap-d0} and
\eqref{eq:Fekete-Dirichlet} into \eqref{eq:JF-definition} and using $h'=s$, we get
\begin{equation}
 J^F(\Gamma_\alpha)=2\log\frac{(1+s)^2}{4s}+6\log s
 -2\left(2\log\frac{s(1+s)}2-\log s\right)=2\log s.
 \label{eq:JA-JF-circle}
\end{equation}

The two energies in \eqref{eq:corrected-arc} contribute
$(-1/4+(b-1)^2/(4b))\log s=\gamma_\beta\log s$.
Since \eqref{eq:arc-partition} gives $Z_{n,b}(C_\alpha)=(2sc)^{A_{n,b}}Z_{n,b}(\Gamma_\alpha)$, we obtain
\begin{align}
 \log\frac{Z_{n,b}(C_\alpha)}{Z_{n,b}(I)}
 &=A_{n,b}\log(2sc)-bn^2\log s+(b-1)n\log\frac{s(1+s)}2
   +\gamma_\beta\log s+o(1)\nonumber\\
 &=bn^2\log(2c)+(1-b)n\log\frac{4c}{1+s}+\gamma_\beta\log s+o(1).
 \label{eq:arc-interval-asymptotic}
\end{align}
Combining \eqref{eq:exact-hard-factorization} and \eqref{eq:arc-hardedge-exact},
then substituting \eqref{eq:K-asymptotic} and \eqref{eq:arc-interval-asymptotic}, we obtain
\begin{align}
 \log P_{n,\beta}(\alpha)
 &=-A_{n,b}\log 2+\log K_{n,b}+\log\frac{Z_{n,b}(C_\alpha)}{Z_{n,b}(I)}
 \label{eq:geometric-normalization}\\
 &=bn^2\log c+(b-1)n\log\frac{1+s}{c}
   +\gamma_\beta\log(2ns)+\log\tau_\beta+o(1).
 \label{eq:geometric-macroscopic}
\end{align}
This proves \eqref{eq:closed-mesoscopic} through the constant term in the macroscopic regime of Theorem~\ref{thm:main}.

\paragraph{AI use disclosure and discussions.} 
During the preparation of the paper, generative AI tools (ChatGPT 5.6 Sol Ultra and 6 Astra) were used extensively.
Most notably, when we sought an analogue of the differential identities used in the Riemann--Hilbert analysis at $\beta=2$, these tools suggested using a Ward identity to express the logarithmic derivative of the relative partition function in terms of two moments for general $\beta>0$ (Proposition~\ref{prop:meso-differential-identity}).

In addition, AI tools were also used in proofreading and general editing. 
The author takes full responsibility for the content of the paper.

\paragraph{Acknowledgements.}
This project was originally intended to be joint work with Christophe Charlier.
The first version of this manuscript was completed in October 2026.
On December 18, 2026, the author presented this work at the \href{https://www.brunel.ac.uk/news-and-events/docs/prog26.pdf\#page=2}{poster session} of the XXII Brunel--Bielefeld Workshop on Random Matrix Theory, held at Brunel University of London.
On December 29, 2026, a closely related preprint by Junwen Liu and Lun Zhang \cite{LiuZhang} was announced on arXiv.
Among other results, they obtained asymptotics for the gap probability in the circular $\beta$-ensemble and large gap asymptotics for the $\mathrm{Sine}_\beta$ process.
The results common to the two papers were obtained independently and simultaneously.
For the circular ensemble, their differential identity (5.2) is equivalent to Proposition~\ref{prop:meso-differential-identity} under the Cayley transformation and the factorization \eqref{eq:exact-hard-factorization}. 
The two proofs differ in how the terms in this identity are estimated, which is also reflected in the respective remainder bounds for fixed $\alpha$ (see Theorem~\ref{thm:main} and \cite[Eq.~(5.15)]{LiuZhang}).
Following the appearance of their preprint, Christophe suggested that I post this manuscript on arXiv without delay as its sole author.
I am particularly grateful to him for suggesting the problem, for the many valuable discussions we had throughout this project, and for his continued support and encouragement.

This work is supported by the European Research Council (ERC) under Grant Agreement No.~101115687.

\end{document}